\documentclass[a4paper,reqno,11pt]{amsart}

\usepackage[english]{babel}
\usepackage[utf8]{inputenc}
\usepackage[T1]{fontenc}

\usepackage[margin=1.5in]{geometry}

\usepackage[alphabetic]{amsrefs}

\usepackage{amsmath}
\usepackage{amstext}
\usepackage{amsfonts}
\usepackage{amssymb}
\usepackage{amsthm}
\usepackage{amsrefs}
\usepackage{mathtools}
\usepackage{dsfont}
\usepackage{color}
\usepackage{graphicx}
\usepackage[colorinlistoftodos]{todonotes}
\usepackage[colorlinks=true, allcolors=blue]{hyperref}
\usepackage{float}
\usepackage{mathrsfs}
\allowdisplaybreaks

\newtheorem{theorem}{Theorem}[section]
\newtheorem{lemma}[theorem]{Lemma}
\newtheorem{prop}[theorem]{Proposition}

\newtheorem{cor}[theorem]{Corollary}
\newtheorem{thm}[theorem]{Theorem}
\newtheorem{lem}[theorem]{Lemma}

\newtheorem{thmintro}{Theorem}

\newtheorem*{cor*}{Corollary}
\newtheorem*{thm*}{Theorem}
\newtheorem*{lem*}{Lemma}

\newtheorem*{prop*}{Proposition}

\theoremstyle{definition}
\newtheorem{definition}[theorem]{Definition}
\newtheorem{defn}[theorem]{Definition}
\newtheorem{example}[theorem]{Example}

\newtheorem*{defn*}{Definition}

\theoremstyle{remark}

\newcommand{\tPi}{\widetilde\Pi}

\newcommand{\Ad}{\operatorname{Ad}}

\newcommand{\cA}{\mathcal{A}}

\newcommand{\cC}{\mathcal{C}}

\newcommand{\cG}{\mathcal{G}}
\newcommand{\cH}{\mathcal{H}}

\newcommand{\cK}{\mathcal{K}}

\newcommand{\bC}{{\mathbb{C}}}

\newcommand{\bN}{{\mathbb{N}}}
\newcommand{\bZ}{{\mathbb{Z}}}

\newcommand{\bR}{{\mathbb{R}}}
\newcommand{\bQ}{{\mathbb{Q}}}

\newcommand{\fE}{\mathfrak{E}}

\newcommand{\vf}{{\varphi}}

\newcommand{\Aut}{{\rm Aut}}

\DeclareMathOperator{\Ind}{Ind}
\newcommand{\EX}{{\mathfrak E}_X}

\newcommand{\G}{\Gamma}

\usepackage[nodisplayskipstretch]{setspace}

\title[Induced representations of operator spaces II]{Induced representations of operator spaces: The discrete case II}

\author[D. P. Blecher]{David P. Blecher}
\address{Department of Mathematics\\ University of Houston\\USA}
\email{dpbleche@central.uh.edu}

\date{\today}

\begin{document}

\begin{abstract}
Let $G$ be a discrete group, $H\leq Z(G)$, and $X$ a real or
complex central $H$-modular operator space. We continue the study
of the induced operator space $X_G$ begun in two joint works, one
with Kalantar and the other with Alam. If $(G,H)$ is admissible,
$\Aut_H(G)$ is amenable and $X$ is $H$-ergodically representable,
then every reasonable $G$-ification of $X$ is standard. Hence if
in addition $G$ is amenable, $X$ has a unique reasonable
$G$-ification.
We also extend to discrete groups most of the remaining results
on $G$-ifications from the earlier paper with Kalantar. For
example, we consider the analogue of the classical imprimitivity
theorem, namely the problem of recognizing the $G$-ifications
among $G$-modular operator spaces.

We develop a theory of weak* $G$-ifications of dual operator
spaces. Even for amenable groups certain features of the norm
theory can fail, such as uniqueness of the weak* standard
$G$-ification. However, we are usually able to obtain  quite interesting variants.
For example, for von Neumann
algebras we obtain, without any amenability hypothesis, a largest
$W^*$-algebra $G$-ification, given by a balanced weak* tensor
product, and a smallest weak* standard one. The latter is
characterized among weak* standard $W^*$-algebra $G$-ifications
by faithfulness of the canonical conditional expectation.
\end{abstract}

\thanks{DB was partially supported by NSF Grant DMS-2154903.}

\maketitle

\tableofcontents
\clearpage

\section{Introduction}
In \cite{BK} Kalantar and the author introduced the induced
representation construction for operator spaces in the case of
finite groups, under the name of $G$-{\em ification}. In \cite{BA} Alam and the author began the
extension of this theory to discrete groups. As pointed out in
\cite{BK}, Ruan's complexification of a real operator space
\cite{RComp} may be viewed as induction from $\bZ_2$ to
$\bZ_4$.

In the present paper we complete the extension of most of the
induced representation theory of \cite{BK} to discrete groups. We obtain very many new results, and also develop a theory of weak* induced
representations of dual operator spaces. We will give a better summary of our main
results several paragraphs below.

Let $G$ be a discrete group, $H\leq Z(G)$, and $X$ a real or
complex central $H$-modular operator space. In \cite{BA} we showed
that if $G$ is amenable the canonical $G$-ification $X_G$ is the
unique standard operator space $G$-ification of $X$. When is it
the unique reasonable $G$-ification? This question already arises
for finite cyclic groups and one-dimensional operator spaces
(see Example~\ref{z6}).

We prove the following result in Section~\ref{Unq}. We recall
the terminology in Section~\ref{background}.

\begin{thmintro} \label{int}
Assume that $G$ is discrete, $H\le Z(G)$ and that the pair $(G, H)$ is admissible (see Definition {\rm \ref{def:erg+good}}). 
Suppose that $\Aut_H(G)$ is amenable and that $X$ is an
$H$-ergodically representable real or complex central $H$-modular
operator space. Then every reasonable operator space $G$-ification
of $X$, abstract or concrete, is standard. If in addition $G$ is
amenable, then $X$ admits a unique reasonable operator space
$G$-ification. \end{thmintro}

Here uniqueness is up to a complete isometry preserving the copy
of $X$ and all its $G$-translates. In Theorem~\ref{thm:Gif-unq} we work with an amenable
subgroup $\G$ of $\Aut_H(G)$. In particular, if $G$ is amenable
and every $g\notin H$ is conjugate to each element of $gH$, then
every $H$-ergodically representable $X$ as above admits a unique
operator space $G$-ification, without any reasonableness
assumption (Corollary~\ref{innerunique}). Actually under a further restriction on some of our groups
 admissibility
may be replaced by the condition that the fixed points
of the canonical action of $\G$ on $X_G$ consist
precisely of the canonical copy of $X$. In this
variant two other hypotheses can also be dropped
(see the Remark following Theorem~\ref{thm:Gif-unq}).

The dependence of uniqueness on the action of $H$ can be quite
subtle. For example, let $G$ be the integer Heisenberg group,
$H$ its center, and suppose that a generator of $H$ acts on a
nonzero complex operator space $X$ as multiplication by
$e^{2\pi i\theta}$, where $\theta\in\bR$. In
Example~\ref{heisenberg} we show that
\[
 X_G\cong A_\theta\otimes_{\min}X,
\]
where $A_\theta$ is the rotation algebra. If $\theta$ is
irrational then $X$ admits a unique operator space $G$-ification,
although $(G,H)$ is not admissible. If $\theta$ is rational then
there is a continuum of mutually nonisometric reasonable
$G$-ifications and no smallest reasonable one.

In Section~\ref{wgif} we develop the theory of weak* $G$-ifications
of dual operator spaces. The smallest and largest matrix norm
results of \cite{BA} have weak* analogues on the algebraic sum of
the translates, but the corresponding uniqueness theorem requires
an additional hypothesis. Indeed, suppose that $G$ is amenable.
Then the canonical weak* $G$-ification $X_G^{\mathsf{w}}$ is a
complete quotient of every weak* standard dual $G$-ification of
$X$, and is the unique such $G$-ification whose coefficient maps
separate points.  In particular, if $[G:H]<\infty$ then $X$ has a unique
weak* standard dual $G$-ification (see Theorem~\ref{thm:weakquot} and Corollary~\ref{cor:weakstandardunique}). 

In Section~\ref{sec:characterization} we ask which
$G$-modular operator spaces are $G$-ifications of central
$H$-modular operator spaces. This may be viewed as generalizing
the question of which complex operator spaces or $C^*$-algebras
arise as complexifications. At the end of that section we give
weak* variants of these results.
In Section~\ref{sec:module} we study the `acting $C^*$-algebra' acting on
the $G$-ification $X_G$ and the corresponding von Neumann algebra acting on the weak* $G$-ification. 

In Section~\ref{mtpd} we study the relation between weak*
$G$-ifications and weak* module tensor products. For a von Neumann
algebra $A$ which is a central $H$-modular dual operator space we
obtain, without any amenability assumption, a largest $W^*$-algebra
$G$-ification
\[
 W^*(G)\bar{\otimes}^{\rm max}_{W^*(H)}A
\]
and a smallest weak* standard one, namely $A_G^{\mathsf{w}}$.
The latter is characterized among the weak* standard ones by
faithfulness of the canonical conditional expectation (see
Theorems~\ref{unifCGifd} and~\ref{smallestCGifd}). These two
constructions coincide if $[G:H]<\infty$
(Proposition~\ref{prop:finiteweak}).  Such results should be useful in the future, for example 
in developing a von Neumann algebra analogue  of Exel's theory of Fell bundles \cite{Exel}.
 We also describe, for
amenable $G$, an intrinsic construction of a largest dual
$G$-ification of an arbitrary central $H$-modular dual operator
space.

In Section~\ref{gif:alginj} we relate the balanced tensor products
in \cite{BA} to the algebraic induced representation.

In Section~\ref{Examples}, besides the Heisenberg group example
mentioned above, we give an example involving the Pauli matrices
in which the unique operator space $G$-ification of a
one-dimensional space is the CAR algebra $A$. This has three
quite different weak* closures, namely $A^{**}$, the hyperfinite
$\mathrm{II}_1$ factor, and a type $\mathrm{I}_\infty$ factor.
The first two are both weak* standard and weak* reasonable,
although in $A^{**}$ all the coefficient maps vanish on a common
nonzero central summand. The third is a dual $G$-ification which
fails to be weak* standard (see Example~\ref{pauli}).

As we mentioned in the introduction to \cite{BA}, our work
also has some intriguing connections with finite projective
geometry and quantum information theory. For example, in the
case of the Heisenberg group over a finite field $\mathbb F_q$,
the $q+1$ points of the projective line over $\mathbb F_q$
correspond to abelian subgroups of $G$ whose associated
$G$-ifications give rise, in the scalar case, to a complete
set of mutually unbiased bases of $\bC^q$. These play an
important role in quantum measurement theory and quantum
state determination. The associated reconstruction formulas
have natural operator space generalizations, valid at every
matrix level. There are also interesting connections with
matrix amplification, quaternification of real operator
spaces, and UHF algebras.

Because of space and time constraints, we have not pursued
these and certain other interesting directions, such as 
foundational results about the operator space
multiplier algebras of the $G$-ification, or given explicit proofs
that all our results are best possible. We may do some of this
elsewhere.

For example, the second author's Ph.D. thesis develops some
aspects of our theory for finite index pairs $(G,H)$. In this
case one can often obtain stronger results with simpler proofs.

\section{Background} \label{background}
For background and preliminary material used in this work, we refer the reader to \cite{BLM,ER,Pisbk} for the operator space aspects, and for real operator spaces 
and their complexification we refer to \cite{RComp,BReal} and references therein.  In particular for technical aspects of the extensive 
dual operator space sections of our paper the reader is referred to \cite{BLM} for this dual theory (particularly Sections 1.4, 1.6, 3.8, and 4.7 there), and to \cite{BReal} for the real case. 
Of course \cite{BK,BA} are our main sources for many of the definitions and perspectives used in our paper, and in particular \cite{BK} studies 
the $G$-ification in the case that $G$ is finite.   We recall the following definitions and facts from \cite[Definition 2.14]{BK}.

\begin{definition}\label{def:modular}
Let $G$ be any group. By a \emph{left $G$-modular operator space} we mean an operator space $X$ (real or complex), equipped with a left action of $G$ by complete isometries such that there is a completely isometric representation $\rho:X\to B(\cH)$ and a unitary representation $\theta:G\to B(\cH)$ such that $\rho(gx)=\theta(g)\rho(x)$ for all $g\in G$ and $x\in X$. We call a triple $(\theta,\rho,\cH)$ as above a (left) \emph{$G$-modular representation} of $X$. Right $G$-modular operator spaces and representations are defined similarly, and a $G$-modular operator space is simultaneously left and right modular. We say that such an $X$ is a \emph{central $G$-modular operator space} if in addition
$\rho(gx)=\theta(g)\rho(x)=\rho(x)\theta(g) = \rho(xg)$ for all $g\in G$ and $x\in X$.

We say that a left $G$-modular operator space $X$ is \emph{faithful} if the action of $G$ on $X$ is faithful. This implies that the representation $\theta$ is faithful.
\end{definition}

A left $G$-modular representation as above gives an action of $G$ on the Hilbert space $\cH$ defined by $g\cdot\xi:=\theta(g)\xi$, and an action of $G$ on $B(\cH)$ defined by $g\cdot T:=\theta(g)T$ for every $g\in G$, $\xi\in\cH$, and $T\in B(\cH)$.

If $G$ is a group acting on an abstract operator space $X$, we  treat group action constructions analogously to the theory of operator modules (see, e.g., Chapters~3 and~4 in \cite{BLM}, with the real case in \cite{BReal}).
 Here $C^*(G)$ is the full group $C^*$-algebra of the discrete group $G$, over the same base field as $X$. See  \cite{BReal} for the real case. We mention some aspects of this  theory in the setting of $G$-modular spaces. The following is  \cite[Theorem 4.1]{BK}.

\begin{theorem}\label{thm:CES}
\begin{enumerate} 
\item The left and right $G$-actions on a (real or complex) $G$-modular operator space $X$ commute automatically; indeed there exists a completely isometric representation $\Pi:X\to B(\cH)$ and a unitary representation $\pi$ of $G$ on $\cH$ such that
\[
\Pi((hx)k)=\Pi(h(xk))=\pi(h)\Pi(x)\pi(k),\qquad h,k\in G,\ x\in X.
\]
If in addition $X$ is a central $G$-modular operator space, then $\pi(G)$ commutes with $\Pi(X)$, and if also the $G$-action is faithful, then $\pi$ is one-to-one.
\item Viewing left and right $G$-actions as actions of $C^*(G)$, there is a bijective correspondence between $G$-modular operator spaces and nondegenerate $C^*(G)$-operator bimodules in the sense of Christensen--Effros--Sinclair. Similarly for left or right $G$-modular operator spaces.
\end{enumerate}
\end{theorem}

For $g\in G$ we write $\Ad_g(k)=gkg^{-1}$ for $k\in G$.
 On a $G$-modular operator space $W$ we also write $\Ad_g(w)=gwg^{-1}$
 for $w\in W$. Each $\Ad_g$ is a complete isometry and
 $\Ad_{gh}=\Ad_g\Ad_h$.

Unlike in \cite{BK}, unless explicitly stated otherwise, the group actions and unitary representations of $H$ in
this paper need not be faithful. We use the same symbol for a unitary representation $\theta$  of $H$  and its associated representation of $C^*(H)$. We write $\theta(C^*(H))$ as $C^*_\theta(H)$.

Representations of a $G$-modular operator space may be chosen to be triples $(\theta,\rho,\cH)$ as above with $\rho(gx)=\theta(g)\rho(x)$ and $\rho(xg)=\rho(x)\theta(g)$ for $g\in G$ and $x\in X$. Henceforth, whenever we write such a triple for a $G$-modular operator space representation we shall assume that these last equations hold.
As mentioned in \cite[Remark 4.2]{BK} one may characterize the left $G$-modular (resp. central $H$-modular) actions on an operator space $X$ in terms of unitaries in the operator space left multiplier $C^*$-algebra $\mathcal A_\ell(X)$ (resp. centralizer algebra $Z(X)=\mathcal A_\ell(X)\cap\mathcal A_r(X)$) and their theory.  See, for example, \cite[Proposition 4.5.8]{BLM}, \cite[Corollary 4.8]{BEZ}, 
and  in the real case \cite[Section 4]{BReal}. Central $H$-modular actions are characterized by the one action being both left and right modular. 

Throughout, $G$ is a discrete group, $H\leq Z(G)$, and $X$ is
a real or complex central $H$-modular operator space, complete as
usual. We set $Q=G/H$, $m=|Q|$, and choose representatives
$g_j$ of the cosets of $H$ in $G$, with $g_1=e$. We write
$\Aut_H(G)$ for the automorphisms of $G$ fixing $H$ pointwise.

\begin{defn}\label{def:erg+good}
We say the action of $H$ on $X$ is \emph{ergodic} (or that $X$ is $H$-ergodic) if 0 is the unique $H$-fixed vector in $X$.
That is, $X^H = (0)$ where $X^H$ denotes the $H$-fixed vectors in $X$. We say that a central $H$-modular operator space $X$ is
\emph{$H$-ergodically representable} if it admits a completely
isometric central $H$-modular representation $(\theta,\rho,\mathcal H)$
for which $\mathcal H^H=(0)$. In this case $X$ is $H$-ergodic.
Indeed, if $x\in X^H$, then the range of $\rho(x)$ is contained in
$\mathcal H^H$, so that $\rho(x)=0$ and hence $x=0$. 

We say the pair $(G, H)$ is \emph{admissible} if there is a subgroup $\G$ of $\Aut_H(G)$ such that $H\subseteq \{g^{-1}\sigma(g) : \sigma\in \G\}$ for every $g\in G\setminus H$.
In this case, we say that the pair $(G, H)$ is $\G$-{admissible}.
\end{defn}

We write $X_G^{\mathsf{f}}$ for the space of functions $\vf:G\to X$
which are finitely supported modulo $H$ and satisfy
$\vf(gh)=h^{-1}\vf(g)$ for $g\in G$, $h\in H$. Thus $X_G^{\mathsf{f}}$
is the algebraic induced representation $\Ind_H^G(X)$. We have
\[
 (g\cdot\vf)(k)=\vf(g^{-1}k),\qquad
 (\vf\cdot g)(k)=\vf(kg^{-1}),\qquad
 \fE_X(x)(k)=\begin{cases}k^{-1}x&k\in H,\\0&k\notin H.\end{cases}
\]
We write $\pi_X(g)\vf=g\cdot\vf$ and
$\pi_X^r(g)\vf=\vf\cdot g^{-1}$. Then
\[
 \vf=\sum_j g_j\cdot\fE_X(\vf(g_j))
     =\sum_j\fE_X(\vf(g_j))\cdot g_j .
\]
We sometimes write $\fE$ for $\fE_X$.

\begin{defn} \label{def:abs-Gif}
By an {\em abstract operator space $G$-ification of $X$} we mean a  pair $(V, \Phi)$ 
where $V$ is a complete $G$-modular  operator space  with 
 $hv = vh$ for $v \in V, h \in H$,  
and $\Phi : X \to V$ is a complete isometry and $H$-intertwiner into $\{ v \in V : g v = v g \; \textrm{for all} \, g \in G \}$.  We also assume that the sum of the spaces $g \, \Phi(X)$ for $gH \,\in\, G/H$ is an algebraic direct sum 
$\bigoplus\nolimits_{gH \,\in\, G/H}^{\mathsf{f}}  \, g \, \Phi(X)$ which is dense in $V$. 
We say that this $G$-ification is {\em standard} if there is a completely contractive 
projection  $\bigoplus\nolimits_{gH \,\in\, G/H}^{\mathsf{f}}  \, g \, \Phi(X)  \to \Phi(X)$  which 
annihilates $(G \setminus H) \cdot \Phi(X)$. 
\end{defn} 

We recall the useful observation following \cite[Definition~3.1]{BA}. Suppose that $V$ is a complete
$G$-modular operator space with $hv=vh$ for $h\in H$, $v\in V$,
and that $j:X\to V$ is a completely contractive $H$-intertwiner
whose range commutes with $G$ and whose translates span a dense
subspace of $V$. If there is a complete contraction $L:V\to X$ with
\[
 Lj=I_X,\qquad L(gj(x))=0\quad(g\notin H,\ x\in X),
\]
then $j$ is a complete isometry and  $(V,j)$ is a standard $G$-ification, with projection $jL$. 

We identify two operator space $G$-ifications  $(V, \Phi)$ and $(W, \Psi)$ of $X$ if there exists a surjective complete isometry 
$j : V \to W$ such that 
$j (\Phi(x) \, g) = \Psi(x) g$ for $x \in X$ and $g \in G$. 
Notice that this implies that $j \circ \Phi = \Psi, j(v g) = j(v) g$ and $j(g v) = g j(v)$ for $v \in V$ and $g \in G$. 

By \cite[Theorem~3.2]{BA} we may realize $V$ completely
isometrically on a Hilbert space $\cK$, with the $G$-actions
given by multiplication on the left and right by a unitary
representation $\pi$ of $G$. We may thus treat abstract and
concrete $G$-ifications interchangeably. For $\G\leq\Aut_H(G)$
we say that $(V,\Phi)$ is {\em $\G$-reasonable} if for every
$\sigma\in\G$ the map
\[
 \Phi(x)g\longmapsto\Phi(x)\sigma(g), \qquad x\in X,\ g\in G,
\]
extends to a surjective complete isometry of $V$. We say
{\em reasonable} if $\G=\Aut_H(G)$.

We recall the construction of $X_G$ from \cite[Section~2]{BA}.
Let $(\theta,\rho,\cH)$ be a completely isometric central
$H$-modular representation of $X$. The induced representation
$\pi_{\cH}$ of $G$ acts by left translation on
\[
\cH_G=\left\{\xi:G\to\cH:
\xi(gh)=\theta(h)^{-1}\xi(g),\,
\sum_j\|\xi(g_j)\|^2<\infty\right\}.
\]
Let $\iota:\cH\to\cH_G$ be the isometry given by
$(\iota\xi)(h)=\theta(h)^{-1}\xi$ for $h\in H$ and zero off $H$.
Put $V_g=\pi_{\cH}(g)\iota$. Then
$V_g^*\xi=\xi(g)$ and $\sum_j V_{g_j}V_{g_j}^*=I$ strongly.
For $\sigma\in\Aut_H(G)$ the unitary $u_\sigma$ on $\cH_G$ is
given by $u_\sigma\xi=\xi\circ\sigma^{-1}$. For $F\in X_G^{\mathsf{f}}$ put
\[
 (I(F)\xi)(g)=\sum_j\rho(F(g_j))\xi(g_j^{-1}g).
\]
Then $V_g^*I(F)V_k=\rho(F(gk^{-1}))$ by \cite[Lemma~2.2]{BA}. The canonical
$G$-ification $X_G$ is the completion of $X_G^{\mathsf{f}}$ in the matrix
norms induced by $I$. It is standard and reasonable, and for
amenable $G$ it is the unique standard $G$-ification of $X$
(see \cite[Proposition~2.7 and Theorem~4.4]{BA}).

Evaluation at $e$ is a complete contraction $X_G\to X$, and
$\fE_X$ followed by evaluation at $e$ is the identity on $X$.
If $\cC=\theta(H)'$, we may view $X_G$ as the closed subspace of
$\cC_G$ generated by the translates of $\rho(X)$.

For a cardinal $m$ and operator space $X$ we write $M_m(X)$ for the operator space of matrices
over $X$ with uniformly bounded finite submatrices.  This is a dual operator space if $X$ is  (see e.g.\ \cite[Sections 1.4 and 1.6]{BLM}). As in
\cite[Subsection~3.2]{BA} write
\[
 g_i g_j^{-1}=g_{r_{ij}}h_{ij},\qquad h_{ij}\in H,\qquad
 V_k=[\delta_{k,r_{ij}}\theta(h_{ij})^{-1}]_{i,j}.
\]
Here the subscript $k$ in $V_k$ is a coset index, whereas in
$V_g=\pi_{\cH}(g)\iota$ above $g$ is a group element.
For the unitary $W:\cH_G\to\cH^{(m)}$ given by
$W\xi=[\xi(g_j)]_j$ we have $V_k=W\pi_{\cH}(g_k)W^*$.
Identifying $X$ with $\rho(X)$, we may view $X_G$ as the
closed subspace $G(X)$ of $M_m(X)$ spanned by the
$V_k(I_m\otimes\rho(X))$. The matrix corresponding to $F\in X_G^{\mathsf{f}}$
is $[F(g_i g_j^{-1})]_{i,j}$.

For a right operator $B$-module $Y$ and a left operator
$B$-module $Z$, we write $Y\otimes_B Z$ for the algebraic
balanced tensor product. We write $Y\otimes^{\rm min}_B Z$
for the operator space quotient of $Y\otimes_{\rm min} Z$
by the closed linear span of
\[
   yb\otimes z-y\otimes bz
   \qquad y\in Y,\ b\in B,\ z\in Z.
\]
There is a canonical linear map from the algebraic balanced
tensor product into this quotient, with dense range. 

Assuming $X$ nontrivial, let $\alpha:C^*(H)\to Z(X)$ be the $*$-homomorphism induced by
the action of $H$, and let $D=\alpha(C^*(H))$. We use the central
action of $D$ on $X$ on either side. Give $D$ the $H$-action
$h\cdot d=\alpha(u_h)d$. For amenable $G$ we have completely
isometric identifications
\[
 X_G\cong C^*(G)\otimes^{\rm min}_{C^*(H)}X
 \cong X\otimes^{\rm min}_D D_G
\]
by \cite[Corollary~4.8]{BA}. Here and below $u_g$ denotes the
canonical unitary associated with $g$ in $C^*(G)$.

\smallskip
{\bf Coefficient maps.} Let $(W,\Phi)$ be any $G$-ification of
$X$, including a dual $G$-ification as in Section~\ref{wgif}.
On the algebraic direct sum
\[
 W^{\mathsf{f}}=\bigoplus_{gH\in G/H}^{\mathsf{f}} g\Phi(X)
\]
let $P$ be the coordinate projection onto the summand $\Phi(X)$
corresponding to $H$, identifying $\Phi(X)$ with $X$. We call
the maps
\[
 P_g:W^{\mathsf{f}}\longrightarrow X,\qquad
 P_g(w)=P(g^{-1}w),\qquad g\in G,
\]
the {\em coefficient maps} of $W$. Indeed, if
$w=\sum_j g_j\Phi(x_j)$ is a finite sum with the cosets $g_jH$
distinct, then $P_{g_j}(w)=x_j$. More generally,
$P_{g_jh}(w)=h^{-1}x_j$ for $h\in H$, and $P_g(w)=0$ if
$gH$ is not one of these cosets. Thus the coefficient maps
always separate points of $W^{\mathsf{f}}$.

For a standard $G$-ification the $P_g$ extend uniquely to
complete contractions on $W$. For a weak* standard dual
$G$-ification they have unique weak* continuous completely
contractive extensions to $W$. Indeed, in each case this follows
from the corresponding property of $P$ by left translation
(see Definitions~\ref{def:abs-Gif} and~\ref{def:abs-Gifd}).
We use the same notation for these extensions. For the canonical
$G$-ifications $X_G$ and $X_G^{\mathsf{w}}$ the coefficient maps
are simply the evaluations $\Psi\mapsto\Psi(g)$.

\section{Uniqueness of the reasonable $G$-ification} \label{Unq}
We next ask when every reasonable operator space $G$-ification
of $X$ can be identified with the canonical one.
For nonamenable groups $G$ it is very easy to find nonunique   reasonable  $G$-ifications.
For example, $C^*(G)$ and $C^*_{\rm red}(G)$ are both standard reasonable $G$-ifications of $\bC$, with $H = \{ e \}$.
Indeed, standardness follows from the canonical tracial
states, and reasonableness follows since every automorphism
of $G$ induces a $*$-automorphism of both $C^*$-algebras. 

We recall the notion of $H$-ergodic representability from
Definition~\ref{def:erg+good}. The following  cases will be useful.

\begin{prop}\label{gif:ergrep}
Let $X$ be an $H$-ergodic central $H$-modular operator space.
Then $X$ is $H$-ergodically representable if $H$ is finite,  or if
$X$ is a 
 $C^*$-algebra,  
 or if $X$ is  a dual operator  space.
\end{prop}
\begin{proof} The finite $H$ case was done in \cite{BK} (see proof of Theorem~3.3 and Remark~3.4 there). 
If $X$ is a dual operator space, $Z(X)$ is a von Neumann
algebra and $X$ is a normal dual operator $Z(X)$-bimodule.
Thus by \cite[Section~3.8]{BLM} we may choose a completely
isometric central $Z(X)$-modular representation
$(\theta,\rho,\mathcal H)$ of $X$ with $\theta$ a normal
unital $*$-representation of $Z(X)$.
Writing $u_h$ for the unitary in $Z(X)$ implementing the
action of $h\in H$, let $p$ be the largest projection in
$Z(X)$ such that $u_h p=p$ for all $h\in H$.
Then $pX\subseteq X^H=(0)$, so that $p=0$.
By normality of $\theta$, the orthogonal projection onto
$\mathcal H^H$ is $0 = \theta(p)$ (since normal unital \(*\)-homomorphisms preserve spectral projections and arbitrary infima of projections).
So $\cH$ is $H$-ergodic.

Now suppose $X=A$ is a $C^*$-algebra. By \cite[Proposition~2.3]{BA}  we may take
$\rho$ to be a faithful nondegenerate $*$-representation of $A$, using
its extension to $M(A)$ to represent the central unitaries implementing
the action. Let $p$ be the orthogonal projection onto $\mathcal H^H$. 
Since $p$ commutes with $\rho(A)$, compression to
$(1-p)\mathcal H$ is a $*$-representation. If $\rho(a)(1-p)=0$, then
\[
 \rho(ha)=\theta(h)\rho(a)=\theta(h)p\rho(a)=\rho(a)
             \qquad(h\in H).
\]
Thus $a\in A^H=(0)$, so the compressed representation is faithful and
hence completely isometric. The restricted representation
of $H$ on $(1-p)\mathcal H$ has no nonzero fixed vector.
\end{proof}

\begin{lem}
Let $\chi$ be the trivial character of $C^*(H)$, let $J=\ker\chi$,
and suppose that $\theta$ is a unitary representation of $H$ on a
Hilbert space $K$. Then $K$ is $H$-ergodic if and only if
$\theta|_J$ acts nondegenerately on $K$.
\end{lem}
\begin{proof}
Let $p$ be the orthogonal projection onto $K^H$. We have
$\theta(b)p=\chi(b)p$ for all $b\in C^*(H)$. Taking adjoints gives
$p\theta(J)=0$, so
\[
 \overline{\operatorname{span}}\theta(J)K
       \subseteq (1-p)K=(K^H)^\perp.
\]
Conversely, if $\xi\perp\theta(J)K$, then $\xi$ is orthogonal to
$(I-\theta(h))K$ for every $h\in H$, since $1-u_h\in J$.
Thus $\theta(h)^*\xi=\xi$ for every $h\in H$, and so $\xi\in K^H$.
This proves equality in the displayed inclusion and hence the lemma.
\end{proof}

\begin{thm}\label{thm:Gif-unq}
Assume that $G$ is a discrete group, $H\le Z(G)$, and that
the pair $(G,H)$ is $\G$-admissible for an amenable subgroup
$\G$ of $\Aut_H(G)$. Let $X$ be an $H$-ergodically representable
central $H$-modular operator space. Then every $\G$-reasonable
operator space $G$-ification $(V,\Phi)$ of $X$, abstract or
concrete, is standard. No $H$-ergodic representability assumption
on $V$ is needed.

If in addition $G$ is amenable, then $X$ admits a unique
$\G$-reasonable operator space $G$-ification. More precisely, for
every such $(V,\Phi)$ the map
\[
 \fE_X(x)\cdot g\longmapsto\Phi(x)g,\qquad x\in X,\quad g\in G,
\]
extends to a surjective complete isometry $X_G\to V$.
In particular, every such $G$-ification is $\Aut_H(G)$-reasonable.
\end{thm}

\begin{proof}
Let $J$ be as in the preceding lemma and take a positive
contractive approximate identity $(e_t)$ for $J$. Choose a completely
isometric central $H$-modular representation $(\theta,\rho,\cH)$
of $X$ with $\cH$ $H$-ergodic. By the lemma $\theta(e_t)\to I$
strongly on $\cH$. Since $\rho(e_t x)=\theta(e_t)\rho(x)$, it
follows that
\[
 \|x\|=\sup_t\|e_t x\|,\qquad x\in X,
\]
and similarly at all matrix levels.

Let $(V,\Phi)$ be a $\G$-reasonable abstract $G$-ification of $X$.
By \cite[Theorem~3.2]{BA} we may realize it concretely on a Hilbert
space $K$, with the $G$-actions given by multiplication by a unitary
representation $\pi$ of $G$. We do not assume that $K$ is
$H$-ergodic. For $\sigma\in\G$ let $\alpha_\sigma$ be the complete
isometry of $V$ taking $\Phi(x)\pi(g)$ to $\Phi(x)\pi(\sigma(g))$.
Let $m$ be a right invariant mean on $\ell^\infty(\G)$ and
define $P:V\to B(K)$ by
\[
 \omega(P(v))=m_\sigma\,\omega(\alpha_\sigma(v)),
 \qquad v\in V,\quad \omega\in B(K)_*.
\]
The same formula at each matrix level shows that $P$ is completely
contractive. Clearly $P$ fixes $\Phi(X)$ pointwise, and
$P\alpha_\tau=P$ for $\tau\in\G$ by right invariance of $m$.
Also $P(\pi(h)v)=\pi(h)P(v)$ since every $\sigma\in\G$ fixes
each $h\in H$.

For $g\notin H$ and $h\in H$ choose $\tau\in\G$ with $\tau(g)=gh$.
Then for $v=\Phi(x)\pi(g)$ we have
\[
 P(v)=P(\alpha_\tau(v))=P(\Phi(x)\pi(gh))
     =P(\pi(h)v)=\pi(h)P(v).
\]
Thus the range of $P(v)$ lies in $K^H$, which is annihilated by
$\pi(e_t)$ since $\chi(e_t)=0$. Hence if
$v=\Phi(x)+\sum_{j=1}^n\Phi(x_j)\pi(g_j)$ for $g_j\notin H,$ 
then $$\pi(e_t)P(v)=\pi(e_t)\Phi(x)=\Phi(e_t x).$$
Consequently
\[
 \|\Phi(x)\|=\sup_t\|e_t x\|
            =\sup_t\|\pi(e_t)P(v)\|\leq\|v\|,
\]
and similarly at all matrix levels. Thus $v\mapsto\Phi(x)$
extends by continuity to a completely contractive projection of
$V$ onto $\Phi(X)$ annihilating $\Phi(X)\pi(G\setminus H)$.
Hence $V$ is standard.

Existence follows from \cite[Proposition~2.7]{BA}. If $G$ is
amenable, the required complete isometry is the inverse of the map
in \cite[Theorem~4.4]{BA}. The last assertion follows
from the reasonableness of $X_G$.
\end{proof}

{\bf Remark.} Admissibility was only used in the uniqueness argument to prove that 
 the $\G$-average of $v \in V$ lies in $\Phi(X)$. 
  With further constraints on some of the groups one may replace 
  admissability here by  the conclusion of \cite[Proposition~2.9]{BA}, namely
$(X_G)^\G=\fE_X(X).$ 
For example suppose that for every $g\in G$ the set
$\{\sigma(g):\sigma\in\G\}$ is finite
(for example, if $\G$ is finite). 
Then in
Theorem~\ref{thm:Gif-unq} we may replace $\G$-admissibility
by the conclusion of \cite[Proposition~2.9]{BA}. Indeed, given a finite sum of translates, average over
the finite permutation group induced by $\G$ on the
union of the orbits of the group elements occurring
in the sum. In $X_G$ the average of any translate
$\fE_X(x)g$, with $g\notin H$, is $\G$-fixed and has
zero identity coefficient, so is zero. The same
algebraic calculation holds in any $\G$-reasonable
$G$-ification $(V,\Phi)$. Since the averaging maps
are completely contractive, this proves standardness.
In fact in this variant we do not require amenability
of $\G$ or $H$-ergodic representability of $X$.

This is closely related to \cite[Remark~3.4]{BK}.
Indeed in the finite group case the above fixed point
condition is equivalent to the conclusion of
\cite[Lemma~2.4]{BK}, which was observed there to
suffice in place of admissibility in the uniqueness
theorem. (Note that 2.4 and 2.5 there turn out to be equivalent.) To see the
 equivalence, note that for
$g\notin H$ the operator
$\sum_{\sigma\in\G}\pi_X(\sigma(g))$
annihilates $\fE_X(X)$ by the preceding averaging
argument, and hence also all its right translates,
since left and right translations commute.
The converse follows immediately by averaging.

\begin{cor}\label{innerunique}
Let $G$ be a discrete amenable group, and let $H\le Z(G)$
be such that $(G,H)$ is $\operatorname{Inn}(G)$-admissible.
Then every $H$-ergodically representable central $H$-modular
operator space $X$ admits a unique abstract operator space
$G$-ification. In particular, every abstract operator space
$G$-ification of $X$ is standard and reasonable.
\end{cor}

\begin{proof}
Every abstract operator space $G$-ification $(V,\Phi)$ of $X$
is $\operatorname{Inn}(G)$-reasonable, since
$$g\Phi(x) \mapsto sgs^{-1}\Phi(x)
= s(g\Phi(x))s^{-1}$$
extends to a complete isometry of $V$, for every $s\in G$.
Since $\operatorname{Inn}(G) \cong G/Z(G)$ is amenable, the result follows from Theorem~\ref{thm:Gif-unq}.
\end{proof}

\begin{example} \label{z6} We show that if $(G,H) = (\bZ_6,\bZ_2)$ and $X = \bC$ with its usual  sign action of $H$, then there exist reasonable G-ifications 
of $X$ which are not  even isometric  as $G$-ifications.   To see this, note that the space of  $3 \times 3$ matrices in the second last paragraph
of \cite{BK} is a commutative $C^*$-algebra, hence is $*$-isomorphic to $\ell^\infty_3$.  Via this isomorphism
it is easy to see that $X$ is identified with $\{ (a,a,a) : a \in \bC \}$, and the action of the generator of $\bZ_6$ is coordinatewise multiplication 
by $(\omega, \bar{\omega}, -1)$ where $\omega = e^{i \pi/3}$. This is the canonical $G$-ification $X_G$ of $X$.
If $0 < t < 1$ and we replace this embedding of $X$ in $\ell^\infty_3$ by $\Phi_t(a) = (a, a, ta)$, keeping the same
$G$-actions, it is easy to see that $(\ell^\infty_3, \Phi_t)$ 
is an abstract $G$-ification of $X$.  Indeed $\Phi_t$ is a complete isometry, and the invertible $G$-bimodule map $S_t:(x,y,z)\longmapsto(x,y,tz)$ takes the original embedding of $X$ to $\Phi_t$, and hence preserves the algebraic direct sum decomposition. However, since $S_t$ is not isometric, these two $G$-ifications are not isometric as $G$-ifications. It is also easy to see that  it is  reasonable, since  $|{\rm Aut}_H(G) | = 2$ as we said at the end of
 \cite{BK}, and the non-identity element of ${\rm Aut}_H(G)$ acts by
 interchanging the first two coordinates.   This example also shows that although the canonical $G$-ification  is the `largest' reasonable $G$-ification of $X$ (see \cite[Theorem~4.3]{BA}), there need exist no `smallest' reasonable  $G$-ification of $X$.  
 \end{example}

 \section{The weak* $G$-ification} \label{wgif} 
 
Throughout this section $G$ is a discrete group with central subgroup $H$.
 
\begin{definition}\label{def:modulard}
Let $G$ be a group. By a \emph{left $G$-modular dual operator space} we mean a dual operator space $X$ (real or complex), equipped with a left action of $G$ by weak* continuous complete isometries such that there exist a weak* continuous completely isometric representation $\rho:X\to B(\cH)$ and a unitary representation $\theta:G\to B(\cH)$ such that $\rho(gx)=\theta(g)\rho(x)$ for all $g\in G$ and $x\in X$. We call a triple $(\theta,\rho,\cH)$ as above a (left) \emph{$G$-modular $W^*$-representation} of $X$. Right $G$-modular dual operator spaces and $W^*$-representations are defined similarly, and a $G$-modular dual operator space is simultaneously left and right modular. We say that such an $X$ is a \emph{central $G$-modular dual operator space} if in addition for some such triple we have
$\rho(gx)=\theta(g)\rho(x)=\rho(x)\theta(g) = \rho(xg)$ for all $g\in G$ and $x\in X$. 
\end{definition}

A left $G$-modular $W^*$-representation as above gives an action of $G$ on the Hilbert space $\cH$ defined by $g\cdot\xi:=\theta(g)\xi$, and an action of $G$ on $B(\cH)$ defined by $g\cdot T:=\theta(g)T$ for every $g\in G$, $\xi\in\cH$, and $T\in B(\cH)$.

If $G$ is a group acting on an abstract dual operator space $X$, we  treat group action constructions analogously to the theory of dual operator modules (see, e.g., Sections~3.8 and~4.7 in \cite{BLM}, and Sections~4 and~7 in \cite{BReal} for the real case).
 Here $W^*(G) = C^*(G)^{**}$,  the full group $W^*$-algebra of the discrete group $G$, over the same base field as $X$. We mention some aspects of this  theory in the setting of $G$-modular spaces. 
 
\begin{theorem}\label{thm:wCES}
\begin{enumerate} 
\item The left and right $G$-actions on a (real or complex) $G$-modular dual operator space $X$ commute automatically; indeed there exist a weak* continuous completely isometric representation $\Pi:X\to B(\cH)$ and a unitary representation $\pi$ of $G$ on $\cH$ such that
\[
\Pi((hx)k)=\Pi(h(xk))=\pi(h)\Pi(x)\pi(k),\qquad h,k\in G,\ x\in X.
\]
If in addition $X$ is a central $G$-modular dual operator space, then $\pi(G)$ commutes with $\Pi(X)$, and if also the $G$-action is faithful, then $\pi$ is one-to-one.
\item Viewing left and right $G$-actions as actions of $W^*(G)$, there is a bijective correspondence between $G$-modular dual operator spaces and unital normal dual $W^*(G)$-operator bimodules in the sense of Sections~{\rm 3.8} and~{\rm 4.7} in \cite{BLM}, with the real case in Sections~{\rm 4} and~{\rm 7} of \cite{BReal}. Similarly for left or right $G$-modular dual operator spaces.
\end{enumerate}
\end{theorem}

\begin{proof} For any dual operator space $X$, $\cA_\ell(X)$ and $\cA_r(X)$ are von Neumann algebras and $X$ is a normal dual operator $\cA_\ell(X)$-$\cA_r(X)$-bimodule by Theorem~4.7.4 and 
Lemma 4.7.5 in \cite{BLM}.   Also $X$ is an operator $C^*(G)$-bimodule by Theorem \ref{thm:CES}, 
with the module actions factoring through $\cA_\ell(X)$ and $\cA_r(X)$.
The corresponding unital $*$-homomorphisms extend uniquely to normal $*$-homomorphisms on $W^*(G)$, so that $X$ is a normal dual operator $W^*(G)$-bimodule.
By Theorem 3.8.3 in \cite{BLM} and the usual direct sum trick (see the end of Theorem 3.3.1 in \cite{BLM}), there exist a weak* continuous completely isometric representation $\Pi:X\to B(\cH)$ and a normal unital $*$-representation $\pi$ of $W^*(G)$ on $\cH$ such that $\Pi(a x b) = \pi(a) \Pi(x) \pi(b)$ for
$a,b \in W^*(G), x \in X$.  Restricting $\pi$ to $G$ gives (1), the last assertions
there following as in Theorem~\ref{thm:CES}.  This also gives the difficult direction in
(2).  The converse follows
by restricting the module actions to $G$. 
\end{proof}

As before, in a $G$-modular $W^*$-representation of a $G$-modular dual operator space
$X$ we assume that $\rho(gx)=\theta(g)\rho(x)$ and $\rho(xg)=\rho(x)\theta(g)$ for $g\in G$ and $x\in X$. 

For a von Neumann algebra $A$ which is a central $H$-modular dual operator space, the canonical unital $*$-homomorphism  $W^*(H)  \to Z(A)$ 
is normal. 

 \subsection{The concrete canonical  weak* $G$-ification} 
 
 If $X$ is a central $H$-modular dual operator space and $(\theta,\rho,\cH)$ is a central $H$-modular $W^*$-representation of $X$, 
we define the {\em concrete canonical weak* $G$-ification} $V$ of $X$ to be the weak* closure of $I(X^{\mathsf{f}}_G)$ in 
$B(\cH_G)$.  Since
\[
V_g^* T V_k = V_{gk^{-1}}^* T V_e \in \rho(X)
\]
for $T \in I(X_G^{\mathsf{f}})$, the same holds for
$T \in V$ by weak* continuity and weak* closedness of $\rho(X)$. Thus there is a
unique function $\Psi_T:G\to X$ satisfying
\begin{equation}\label{eq:compressiond}
V_g^*TV_k= \rho(\Psi_T(gk^{-1})),
\qquad g,k\in G.
\end{equation} 
Thus for $h\in H$ and $g\in G$ we have
\[
\Psi_T(gh)=\rho^{-1}(V_g^*TV_{h^{-1}})
=\rho^{-1}(\rho(\Psi_T(g))\theta(h^{-1}))
=h^{-1}\Psi_T(g).
\]
Since the ranges of the $V_{g_j}$ span a dense subspace of $\cH_G$, $\Psi_T$ determines $T$.
We write $X_G^{\mathsf{w}}$ for the space of functions $\Psi_T$
for $T\in V$, equipped with the dual operator
space structure induced by the identification
$\Psi_T\longmapsto T$. Writing $I(\Psi_T)=T$, we have $V=I(X_G^{\mathsf{w}})$. Clearly $X_G$ is completely isometrically contained in
$X_G^{\mathsf{w}}$ as a weak* dense subspace, since $I(X_G)$
is the norm closure of $I(X_G^{\mathsf{f}})$ in $B(\cH_G)$. 

The actions of $G$ on $I(X_G^{\mathsf{f}})$ extend to $I(X^{\mathsf{w}}_G)$ by
\[
 g\cdot T=\pi_{\mathcal H}(g)T,\qquad T\cdot g=T\pi_{\mathcal H}(g).
\]
We have \[
 \Psi_{g\cdot T}(k)=\Psi_T(g^{-1}k),\qquad
 \Psi_{T\cdot g}(k)=\Psi_T(kg^{-1}).
\]
This follows immediately from (\ref{eq:compressiond}),
since $\pi_{\cH}(g)V_k=V_{gk}$ and multiplication by
$\pi_{\cH}(g)$ on either side is weak* continuous.

If $\cC = \theta(H)'$ then the concrete canonical weak* $G$-ification of $\cC$ is 
a von Neumann algebra, and $I(X_G^{\mathsf{w}})$ is the weak* closed subspace of the canonical weak* $G$-ification of
$\mathcal C$ generated by the $G$-translates of the copy of $X$.

For a von Neumann algebra $A$ which is a central
$H$-modular dual operator space, we use a faithful normal unital $*$-representation as in \cite[Proposition~2.4]{BA}. Then the concrete canonical
weak* $G$-ification $I(A_G^{\mathsf{w}})$ of $A$ on $\cH_G$
is a von Neumann algebra whose product and involution
are given by the expected formulas 
\[
\Psi_{ST}(g)=(\Psi_S*\Psi_T)(g)
=\sum_j\Psi_S(g_j)\,\Psi_T(g_j^{-1}g), 
\qquad
\Psi_{T^*}(g)=\Psi_T(g^{-1})^*.
\]
This follows by the same calculation as in \cite[Subsection~2.1]{BA}, but with the sums converging weak* (since 
$\sum_{j} \, V_{g_j^{-1}g} V_{g_j^{-1}g}^* = I$ strongly). 

\begin{definition}\label{def:concreted}
 A \emph{concrete dual $G$-ification} of $X$ is a quadruple $(V,\pi,\Pi,\cK)$, where $\pi$ is a unitary representation of $G$ on $\cK$, $V$ is a weak* closed subspace of $B(\cK)$, and $\Pi:X\to V$ is a weak* continuous complete isometry satisfying the following conditions.
\begin{enumerate}
\item $\Pi(X)\subseteq\pi(G)'$.
\item $\Pi(hx)=\pi(h)\Pi(x)$ for $h\in H,\ x\in X$.
\item The correspondence
\[
g \cdot \fE_X(x)\longmapsto \pi(g) \Pi(x)
\]
induces a linear isomorphism $\tPi$ of $X_G^{\mathsf{f}}$ onto a weak* dense linear subspace of $V$.
\end{enumerate}
We say that this $G$-ification is {\em weak* standard} if there is a weak* continuous  completely contractive 
projection  $V \to \Pi(X)$  which 
annihilates $\pi(G \setminus H) \cdot \Pi(X)$. 
\end{definition}

For $\sigma\in\Aut_H(G)$ the canonical action of $\sigma$
on $X_G^{\mathsf{f}}$ induces a linear bijection of $\tPi(X_G^{\mathsf{f}})$
given by
\[
\alpha_\sigma(\pi(g)\Pi(x))=\pi(\sigma(g))\Pi(x),
\qquad g\in G,\ x\in X.
\]
For $\G\leq\Aut_H(G)$ we say that $(V,\pi,\Pi,\cK)$ is weak* $\G$-reasonable if,
for every $\sigma\in\G$, $\alpha_\sigma$ extends to a
weak* continuous surjective complete isometry of $V$. 
We say that it is weak* reasonable if $\G=\Aut_H(G)$.

\begin{prop} \label{reasGtiond} Let $X$ be a central $H$-modular dual operator space. Then the concrete canonical weak* $G$-ification $$(I(X^{\mathsf{w}}_G),\pi_{\cH}, I \circ \fE_X , \cH_G)$$ is a weak* reasonable and weak* standard 
concrete dual $G$-ification of $X$. \end{prop}

\begin{proof}  Most of this follows as in \cite[Proposition~2.7]{BA}, taking $\tPi = I$ on $X^{\mathsf{f}}_G$. 
Also $I\circ\fE_X$ is weak* continuous by \cite[Lemma~2.1]{BA}, since $\rho$ is.
Define the action of $\sigma\in\operatorname{Aut}_H(G)$ on $T \in I(X^{\mathsf{w}}_G)$ by $u_\sigma T u_\sigma^*$. 
Thus the action on $I(X^{\mathsf{f}}_G)$ extends to $I(X^{\mathsf{w}}_G)$ by weak* continuous  complete isometries,
giving weak* reasonableness.  Since $u_\sigma V_g=V_{\sigma(g)}$, by
(\ref{eq:compressiond}) we have
\[
\rho(\Psi_{u_\sigma T u_\sigma^*}(g))
=V_{\sigma^{-1}(g)}^*TV_e
=\rho(\Psi_T(\sigma^{-1}(g))).
\]
Thus the action of $\sigma$ on $X_G^{\mathsf{w}}$, viewed as a
space of functions on $G$, is given by
$\vf\mapsto\vf\circ\sigma^{-1}$. 
 Finally, that this $G$-ification is weak* standard follows from equation (\ref{eq:compressiond}) because the canonical projection takes $T$ to the image of $\Psi_T(e)$, and $\rho(\Psi_T(e)) = \iota^* T \iota$ and \(\rho^{-1}\) is weak* continuous on its range.  
 \end{proof}

\subsection{Abstract weak* $G$-ifications} \label{agd}

\begin{defn} \label{def:abs-Gifd}
By an {\em abstract dual  $G$-ification of $X$}
we mean a pair $(V,\Phi)$ where $V$ is a $G$-modular dual
operator space with $hv=vh$ for $v\in V$, $h\in H$, and
$\Phi:X\to V$ is a weak* continuous completely isometric
$H$-intertwiner whose range commutes with $G$. We also
require that the sum of the spaces $g\Phi(X)$, for
$gH\in G/H$, be direct and weak* dense in $V$.
We say that this $G$-ification is {\em weak* standard} if there
is a weak* continuous completely contractive projection
of $V$ onto $\Phi(X)$ annihilating
$(G\setminus H)\cdot\Phi(X)$.
\end{defn}

As before, suppose that $V$ is a $G$-modular dual operator
space with $hv=vh$ for $h\in H$, $v\in V$, and that
$j:X\to V$ is a weak* continuous completely contractive
$H$-intertwiner whose range commutes with $G$ and whose
translates span a weak* dense subspace of $V$. If there
is a weak* continuous complete contraction $L:V\to X$ with
\[
 Lj=I_X,\qquad L(gj(x))=0\quad (g\notin H,\ x\in X),
\]
then $j$ is a complete isometry and $(V,j)$ is a weak* standard
dual $G$-ification of $X$, with projection $jL$.  The proof of this is a routine 
modification of the argument after Definition \ref{def:abs-Gif}. 

We identify two dual  $G$-ifications  $(V, \Phi)$ and $(W, \Psi)$ of $X$ if there exists a surjective weak* continuous  complete isometry 
$j : V \to W$ such that 
$j (\Phi(x) \, g) = \Psi(x) g$ for $x \in X$ and $g \in G$. 

Every concrete dual $G$-ification $(V, \pi, \Pi, \cK)$ of $X$ may be viewed as an abstract dual  $G$-ification of $X$.  Indeed $V$ is a normal dual  operator $W^*(G)$-bimodule, and hence is 
a $G$-modular dual operator space. 
The other conditions of being an  abstract dual $G$-ification are obvious. The next result shows that every abstract dual $G$-ification of $X$
may be identified in the sense above with  an appropriate concrete dual $G$-ification.   Thus for the most part we may treat concrete and abstract dual $G$-ifications interchangeably.

\begin{thm} \label{abscod} 
Let $G$ and $H$ be as above, with $H\le Z(G)$,  and let $(V, \Phi)$ be an abstract dual $G$-ification of $X$.
Then there exist a unitary representation $\pi$ of $G$
on a Hilbert space $\cK$ and a weak* continuous  completely isometric
representation $\Psi: V \to B(\cK)$ such that
$(\Psi(V), \pi, \Psi \circ \Phi, \cK)$ is a concrete dual $G$-ification of $X$, and 
$(\Psi(V), \Psi \circ \Phi)$ is identifiable with
$(V,\Phi)$ in the sense above. If $V$ is a weak* standard dual $G$-ification
then so is $W = \Psi(V)$.
\end{thm}

\begin{proof}
The proof is essentially the same as that of
\cite[Theorem~3.2]{BA}, using Theorem~\ref{thm:wCES}
and weak* density in place of norm density. Note that
$\Psi$ is a weak* homeomorphism onto its weak* closed
range, so that weak* standardness is preserved.
\end{proof}

The canonical action of $\Aut_H(G)$ on the algebraic
direct sum above is given by
\[
\alpha_\sigma(\Phi(x)g)=\Phi(x)\sigma(g),
\qquad x\in X,\ g\in G.
\]
As above, we say that $(V,\Phi)$ is {\em weak*
$\G$-reasonable} if these maps extend to weak* continuous
surjective complete isometries of $V$ for $\sigma\in\G$.
We say that it is {\em weak* reasonable} if
$\G=\Aut_H(G)$.

An abstract dual $G$-ification $(V,\Phi)$ of a von Neumann
algebra $A$ (which is also a central $H$-modular dual
operator space) will be called a {\em von Neumann algebra (or $W^*$-algebra) 
$G$-ification of $A$} if $V$ is a von Neumann algebra,
$\Phi$ is a normal unital $*$-homomorphism, and the left
and right actions of $G$ on $V$ are given by left and
right multiplication, respectively, by the unitaries of
a unitary representation of $G$ in $V$.

Since $\pi_{\cH}(g)=I(g\cdot\fE_A(1))$
belongs to $I(A_G^{\mathsf{w}})$ for $g\in G$, the left and
right $G$-actions are given by multiplication by unitaries
in this von Neumann algebra. Thus \(I(A_G^{\mathsf{w}})\) is a von Neumann algebra \(G\)-ification of \(A\).

\subsection{The matrix representation of the canonical weak* $G$-ification} \label{mrepd}

Let $G$ be a discrete group, let $H\leq Z(G)$, and let $X$ be a real
or complex central $H$-modular dual operator space. Set $m=|G/H|$. We show
directly from the convolution construction that the canonical weak*
$G$-ification $X_G^{\mathsf{w}}$ may be realized completely isometrically as a weak* 
closed subspace of $M_m(X)$.  Indeed fix a central $H$-modular $W^*$-representation $(\theta,\rho,\cH)$ of $X$. Identifying $X$ with $\rho(X)$ and using the notation of \cite[Subsection~3.2]{BA}, we
define $G^{\mathsf{w}}(X)$ to be the weak* closure in $M_m(X)$ of the span of the $V_k (I_m \otimes \rho(X))$. 
That is, we take the weak* closed span of the $[\delta_{k,r_{ij}} h_{ij}^{-1} x ]$ for all $k$ and $x \in X$.   Define  $W : \cH_G \to \cH^{(m)}$ to be the  unitary  $W(\varphi) = [\varphi(g_j)]$, as before.

\begin{lemma}
\label{mfgd}
With $W$ and the $V_j$ as in \cite[Lemma~3.4]{BA}, the sum of the subspaces $V_j (I_m \otimes \rho(X))$
is direct. Moreover, $T \mapsto W T W^*$ is a weak* continuous complete
isometry from $I(X^{\mathsf{w}}_G)$ onto $G^{\mathsf{w}}(X)$ taking the element
$I(\fE(x) \cdot g_j)$ to
\[
(I_m \otimes \rho(x)) V_j = V_j (I_m \otimes \rho(x)).
\]
Indeed, $G^{\mathsf{w}}(X)$ is a $G$-modular dual operator space and a weak* standard
abstract dual $G$-ification of $X$, and may be
identified with the canonical weak* $G$-ification $I(X^{\mathsf{w}}_G)$
as an abstract dual $G$-ification of $X$. Moreover, 
 $$W T W^* = [\rho(\Psi_T(g_i g_j^{-1}))]_{i,j} \; , \qquad T \in I(X^{\mathsf{w}}_G).$$  That is, the matrix in $M_m(X)$ corresponding to $\Psi \in X^{\mathsf{w}}_G$ is
$[\Psi(g_i g_j^{-1})]$. 
\end{lemma}

\begin{proof}
By \cite[Lemma~3.4]{BA}, conjugation by $W$ takes $I(X_G^{\mathsf{f}})$ onto
the algebraic direct sum above. Since conjugation by $W$ is
a weak* homeomorphism, it takes $I(X_G^{\mathsf{w}})$ onto $G^{\mathsf{w}}(X)$.
It intertwines the $G$-actions by weak* continuity, and weak*
standardness follows from Proposition~\ref{reasGtiond}.
As in the proof of \cite[Lemma~3.4]{BA}, the $(i,j)$-entry of
$W T W^*$ is $V_{g_i}^* T V_{g_j}$, so the last formula
follows from (\ref{eq:compressiond}).
\end{proof}

\begin{cor} \label{csmcd}
Let $A$ be a $W^*$-algebra which is also a central
$H$-modular dual operator space, represented as in
the paragraph preceding Definition {\rm \ref{def:concreted}}. Then $G^{\mathsf{w}}(A)$
is a $W^*$-algebra and a $W^*$-algebra $G$-ification
of $A$, and may be identified with the canonical von Neumann
algebra $G$-ification $A^{\mathsf{w}}_G$.
\end{cor}

We will often view the $G$-ification $X^{\mathsf{w}}_G$ as the
subspace $G^{\mathsf{w}}(X) \subseteq M_m(X)$ above, where
$m = |G/H|$. For example, we have the following.

\begin{cor}\label{thm:Gif-map-isomw}
Assume $H\le Z(G)$ as usual. Let $X$ and $Y$ be central
$H$-modular dual operator spaces. A weak* continuous
$H$-intertwiner $T:X\to Y$ is completely isometric
(resp.\ completely contractive) if and only if the map
$T_G:X_G^{\mathsf{f}}\to Y_G^{\mathsf{f}}$ given by
\[
 (T_G\Psi)(g)=T(\Psi(g)), \qquad g\in G,
\]
extends to a weak* continuous complete isometry
(resp.\ complete contraction) from $X_G^{\mathsf{w}}$ to $Y_G^{\mathsf{w}}$.
\end{cor}

\begin{proof}
Suppose that $T$ is completely isometric (resp.\ completely
contractive). By \cite[1.2.26 and Corollary 1.6.3 (2)]{BLM} the map
\[
 M_m(X)\to M_m(Y), \qquad [x_{ij}]\longmapsto [T(x_{ij})],
\]
is weak* continuous and completely isometric
(resp.\ completely contractive).
By Lemma~\ref{mfgd} this map takes the matrix corresponding
to $\Psi\in X_G^{\mathsf{f}}$ to that corresponding to $T_G\Psi$.
Thus by weak* continuity it takes $G^{\mathsf{w}}(X)$ into
$G^{\mathsf{w}}(Y)$, giving the desired extension. 

The converse follows from the fact that
$T_G(\fE_X(x))=\fE_Y(T(x))$ for $x\in X$, and that
$\fE_X$ and $\fE_Y$ are complete isometries.
\end{proof} 

{\bf Remark.} The assertions at the end of
\cite[Remark~4.4]{BK} hold for arbitrary discrete groups $G$.
The formulas below for functions finitely supported modulo $H$
do not require completeness. For the norm-closed $G$-ifications
we take $X$ and, in the module case, $A$ to be complete, as in
Section~\ref{background}. If these spaces are not norm closed,
we first pass to their norm closures, extending the $H$-actions
and the module operations by continuity.

Indeed if $X$ is a unital operator space then so is $X_G$,
since in the matrix representation $G(X)\subseteq M_m(X)$
of \cite[Lemma~3.4]{BA} the element $\fE_X(1)$ corresponds
to $I_m\otimes 1_X$. If $X$ is an operator system then
$(hx)^*=h^{-1}x^*$ for $h\in H$ and $x\in X$, since $H$
acts by unitary central multipliers. Thus if
$\Psi\in X_G^{\mathsf{f}}$ then so is the function
$\Psi^\sharp$ defined by
\[
 \Psi^\sharp(g)=\Psi(g^{-1})^*,\qquad g\in G.
\]
Since
\[
 [\Psi(g_i g_j^{-1})]_{i,j}^*
 =[\Psi^\sharp(g_i g_j^{-1})]_{i,j},
\]
it follows by norm closure that $G(X)$ is an operator
subsystem of $M_m(X)$.

Similarly, if $A$ is a central $H$-modular operator algebra
with $h(ab)=(ha)b=a(hb)$, and $X$ is a left operator
$A$-module with
\[
 (ha)x=h(ax)=a(hx),\qquad h\in H,\ a\in A,\ x\in X,
\]
then $X_G$ is a left operator $A_G$-module. Indeed $M_m(X)$
is a left operator $M_m(A)$-module, and
$G(A)G(X)\subseteq G(X)$ by the convolution formula and
norm closure, as in the proof of \cite[Theorem~6.2]{BK}.
More precisely, under the matrix identifications we have
\[
 (g\cdot\fE_A(a))(k\cdot\fE_X(x))
       =gk\cdot\fE_X(ax),\qquad g,k\in G.
\]
Similarly for right modules and bimodules.

All of the above have a weak* variant. Here we choose weak*
homeomorphic completely isometric representations of the dual
operator spaces $X$ and, when present, $A$ with weak* closed
ranges. Thus if $X$ is a dual operator system
(resp.\ unital dual operator space) then so is
$X_G^{\mathsf{w}}$. In the complex case the existence of the
requisite weak* continuous unital completely isometric
representations of $X$ follows from Blecher and Magajna
\cite[Theorems~1.1 and~2.8]{BM}, respectively. In the real case
one applies these results to the complexification and restricts
to $X$. The argument above now applies using Lemma~\ref{mfgd}
and the weak* continuity of the involution in the operator
system case.

Also if $A$ is a dual operator algebra and $X$ is a normal dual
operator $A$-module, with the same compatibility conditions as
above, then $X_G^{\mathsf{w}}$ is a normal dual operator
$A_G^{\mathsf{w}}$-module. Indeed, by separate weak* continuity
of the module action we may take weak* closures successively
in the two variables. Starting with $G(A)G(X)\subseteq G(X)$
and fixing the first factor, we obtain
$G(A)G^{\mathsf{w}}(X)\subseteq G^{\mathsf{w}}(X)$.
Fixing the second factor now gives
\[
 G^{\mathsf{w}}(A)G^{\mathsf{w}}(X)\subseteq G^{\mathsf{w}}(X).
\]

\begin{prop} \label{ifgFP} 
Assume that the action of $H$ on $X$ is ergodic and the pair $(G, H)$ is $\G$-admissible for some $\G\le \Aut_H(G)$. Then
\[
\fE_X(X) = (X^{\mathsf{w}}_G)^{\G} .
\] \end{prop}

The proof is the same as before, viewing $X^{\mathsf{w}}_G$ as $X$-valued functions on $G$.

We end this section with a weak* variant of \cite[Theorem~4.4]{BA}.

\begin{thm}\label{thm:weakquot}
Let $G$ be a discrete group, $H\leq Z(G)$, and let $(W,\Phi)$
be a weak* standard dual $G$-ification of a central $H$-modular
dual operator space $X$. Write $P:W\to X$ for the projection
in Definition~{\rm \ref{def:abs-Gifd}}, identifying $\Phi(X)$ with $X$.
Then there is a unique weak* continuous
completely contractive $G$-bimodule map
\[
 r:W\longrightarrow X_G^{\mathsf{w}},\qquad
 r(g\Phi(x))=g\cdot\fE_X(x),\qquad g\in G,\ x\in X.
\]
The range of $r$ is weak* dense. If $G$ is amenable then $r$ is
a complete quotient map. Indeed at each matrix level it maps
the closed unit ball onto the closed unit ball. In this case
$r$ is a surjective complete isometry if and only if the
coefficient maps $w\mapsto P(g^{-1}w)$, $g\in G$, separate
the points of $W$.
\end{thm}

\begin{proof}
By Theorem~\ref{abscod} we may take $W$ concrete, with the $G$-actions
given by multiplication by a unitary representation $\pi$. Let
$p:G\to Q=G/H$ be the quotient map. For each $\alpha\in Q$ choose
$g_\alpha\in G$ with $p(g_\alpha)=\alpha$, taking $g_H=e$.
For $g\in G$ and a coset $\beta\in Q$, the product $p(g)\beta$
is taken in $Q$. Since $p(gg_\beta)=p(g)p(g_\beta)=p(g)\beta$,
the elements $gg_\beta$ and $g_{p(g)\beta}$ of $G$ represent the
same coset, although they need not be equal. Put $m=|Q|$, $u_\alpha=\pi(g_\alpha)$ and
$d_{\alpha\beta}=g_\alpha g_\beta^{-1}$. Consider the maps
\[
 T(w)=[P(u_\alpha^*wu_\beta)]_{\alpha,\beta\in Q},\qquad
 J(\Psi)=[\Psi(d_{\alpha\beta})]_{\alpha,\beta\in Q}.
\]
The estimate in the proof of \cite[Theorem~4.4]{BA} gives
$\|[P(u_\alpha^*wu_\beta)]_{\alpha,\beta\in F}\|\leq\|w\|$
for every finite $F\subseteq Q$, and similarly at all matrix levels.
It uses only complete contractivity of $P$ and its values on the
translates of $\Phi(X)$. Thus $T:W\to M_m(X)$ is completely
contractive. Each entry is weak* continuous, so $T$ is weak*
continuous on the unit ball by \cite[Corollary~1.6.3 (1)]{BLM},
and hence on $W$ by the Krein--Smulian theorem.

By Lemma~\ref{mfgd}, $J$ is a weak* homeomorphic complete isometry
of $X_G^{\mathsf{w}}$ onto $G^{\mathsf{w}}(X)$. For $s\in G$ and
$x\in X$, since $\Phi(x)$ commutes with $\pi(G)$ and $H$ is central,
\[
 T(s\Phi(x))_{\alpha\beta}
 =P((g_\alpha^{-1}sg_\beta)\Phi(x))
 =\begin{cases}
 hx & \text{if }s=d_{\alpha\beta}h,\ h\in H,\\
 0 & \text{if }s\notin d_{\alpha\beta}H.
 \end{cases}
\]
This is $\fE_X(x)(s^{-1}d_{\alpha\beta})$, so
$T(s\Phi(x))=J(s\cdot\fE_X(x))$. Since $T$ is weak* continuous,
$\operatorname{span}G\Phi(X)$ is weak* dense and $G^{\mathsf{w}}(X)$
is weak* closed, $T(W)\subseteq G^{\mathsf{w}}(X)$. Hence
$r=J^{-1}T$ is a weak* continuous complete contraction with
$r(s\Phi(x))=s\cdot\fE_X(x)$.

Since $\Phi(x)$ and $\fE_X(x)$ both commute with $G$, for $a,b,s\in G$
we have
\[
 r(a(s\Phi(x))b)=r(asb\Phi(x))
 =(asb)\cdot\fE_X(x)=a\cdot r(s\Phi(x))\cdot b .
\]
By linearity and weak* continuity, $r(awb)=a\cdot r(w)\cdot b$
for all $w\in W$. Weak* density of the generating span gives uniqueness,
and the range is weak* dense since it contains $X_G^{\mathsf{f}}$.
As $u_H=I$, the $(H,H)$-entry of $J(r(w))=T(w)$ gives
$r(w)(e)=P(w)$ for $w\in W$. Hence
\begin{equation}\label{eq:weakquotcoeff}
 r(w)(g)=(g^{-1}\cdot r(w))(e)=r(g^{-1}w)(e)=P(g^{-1}w),
 \qquad w\in W,\ g\in G.
\end{equation}

Suppose now that $G$ is amenable and let $\Psi$ be in the closed
unit ball of $X_G^{\mathsf{w}}$. For each nonempty finite subset $F$
of $Q$ let $R_F=|F|^{-1/2}[u_\alpha]_{\alpha\in F}$ be the row
operator. Define $w_F\in W$ by
\[
 w_F=R_F[\Phi(\Psi(d_{\alpha\beta}))]_{\alpha,\beta\in F}R_F^*
     =\frac{1}{|F|}\sum_{\alpha,\beta\in F}
       u_\alpha\Phi(\Psi(d_{\alpha\beta}))u_\beta^*.
\]
Since $R_FR_F^*=I$ and $\Phi$ is completely isometric, we have
\[
 \|w_F\|\leq\|[\Phi(\Psi(d_{\alpha\beta}))]_{\alpha,\beta\in F}\|
 =\|[\Psi(d_{\alpha\beta})]_{\alpha,\beta\in F}\|\leq\|J(\Psi)\|\leq 1.
\]
Fix $g\in G$. Commuting $\Phi(x)$ past $u_\beta^*$ gives
$u_\alpha\Phi(x)u_\beta^*=\pi(d_{\alpha\beta})\Phi(x)$.
Applying~(\ref{eq:weakquotcoeff}) to $w_F$ therefore gives
\[
 |F|\,r(w_F)(g)=|F|\,P(g^{-1}w_F)
 =\sum_{\alpha,\beta\in F}
 P\big((g^{-1}d_{\alpha\beta})\Phi(\Psi(d_{\alpha\beta}))\big).
\]
Since $P$ annihilates $s\Phi(X)$ for $s\notin H$, the
$(\alpha,\beta)$ summand vanishes unless
\[
 g^{-1}d_{\alpha\beta}\in H
 \quad\Longleftrightarrow\quad g_\alpha H=gg_\beta H
 \quad\Longleftrightarrow\quad \alpha=p(g)\beta .
\]
In that case $d_{\alpha\beta}=gh$ for some $h\in H$, and the summand is
$h\Psi(gh)=\Psi(g)$ by covariance. Each $\alpha\in F\cap p(g)F$
occurs in exactly one such pair, with $\beta=p(g)^{-1}\alpha\in F$.
Consequently
\[
 r(w_F)(g)=\frac{|F\cap p(g)F|}{|F|}\,\Psi(g).
\]
Along a left F{\o}lner net in the amenable group $Q$ the ratio tends
to $1$ for each $g$. Taking $g=d_{\alpha\beta}$ gives entrywise norm
convergence of $J(r(w_F))$ to $J(\Psi)$. Since $\|J(r(w_F))\|\leq 1$,
\cite[Corollary~1.6.3 (1)]{BLM} gives weak* convergence in $M_m(X)$.
Applying $J^{-1}$ gives $r(w_F)\to\Psi$ weak* by Lemma~\ref{mfgd}.
By weak* compactness, $(w_F)$ has a cluster point $w$ in the closed
unit ball of $W$, and weak* continuity of $r$ gives $r(w)=\Psi$.

Replacing $u_\alpha$ by $I_k\otimes u_\alpha$ and $\Phi$ by $\Phi_k$
gives the same conclusion at every matrix level. Thus $r$ is a
complete quotient map and is a complete isometry exactly when it is
one-to-one. By~(\ref{eq:weakquotcoeff}) this is equivalent to the coefficient maps
separating points.
\end{proof}

We mention without proof that, for fixed $H\leq Z(G)$, the
validity of the coefficient separation criterion in
Theorem~\ref{thm:weakquot} for all $X$ and $(W,\Phi)$ as above
characterizes amenability of $G$. The same is true of the
complete quotient assertion.

\bigskip

{\bf Remark.} For any discrete $G$ the canonical weak*
$G$-ification $X_G^{\mathsf{w}}$ induces on $X_G^{\mathsf{f}}$
the {\em smallest} matrix norms among all weak* standard dual
$G$-ifications of $X$. This follows from the complete contractivity
of $r$ in Theorem~\ref{thm:weakquot}.

Suppose now that $G$ is amenable. Then $X_G^{\mathsf{w}}$
also induces on $X_G^{\mathsf{f}}$ the {\em largest} matrix
norms among all dual $G$-ifications of $X$. Indeed, for such
a $(W,\Phi)$ the map
\[
 q_0:X_G^{\mathsf{f}}\longrightarrow W,\qquad
 q_0(g\cdot\fE_X(x))=g\Phi(x),\qquad g\in G,\ x\in X,
\]
is completely contractive by \cite[Theorem~4.3]{BA} applied to
the norm closed span of $G\Phi(X)$. However, $q_0$ need not
extend weak* continuously to $X_G^{\mathsf{w}}$, even if $W$
is weak* standard and weak* reasonable (see the remark following
Theorem~\ref{unifCGifd}).

If $W$ is weak* standard, such an extension exists if and only
if the coefficient maps $w\mapsto P(g^{-1}w)$, $g\in G$, separate
points of $W$. Indeed by weak* density any such extension is
inverse to the map $r$ in Theorem~\ref{thm:weakquot}. Conversely,
if the coefficient maps separate points then $r^{-1}$ is a weak*
continuous complete isometry by that theorem.
For a weak* standard $W^*$-algebra $G$-ification this condition
is equivalent to faithfulness of the canonical conditional
expectation by Theorem~\ref{smallestCGifd}.

We thus obtain the following weak* analogue of the last part
of \cite[Theorem~4.4]{BA}.

\begin{cor}\label{cor:weakstandardunique}
Let $G$ be a discrete amenable group, $H\leq Z(G)$, and $X$ a
central $H$-modular dual operator space. All weak* standard dual
$G$-ifications of $X$ induce the same matrix norms on
$X_G^{\mathsf{f}}$. Moreover, $X_G^{\mathsf{w}}$ is the unique
weak* standard dual $G$-ification of $X$ whose coefficient maps
separate points, and every such $G$-ification is weak* reasonable.
In particular, if $[G:H]<\infty$ then $X_G^{\mathsf{w}}$ is
the unique weak* standard dual $G$-ification of $X$.
\end{cor}

\begin{proof}
Let $(W,\Phi)$ be a weak* standard dual $G$-ification of $X$.
With the notation of the preceding remark, $q_0$ and $r$ are
complete contractions and $rq_0$ is the identity on
$X_G^{\mathsf{f}}$. Thus $q_0$ is a complete isometry.

By Proposition~\ref{reasGtiond} the canonical weak*
$G$-ification is weak* standard and weak* reasonable, and its
coefficient maps separate points since they are evaluations.
Suppose that the coefficient maps of $W$ separate points.
Since $r(w)(g)=P(g^{-1}w)$, this says precisely that $r$ is
one-to-one. Thus by Theorem~\ref{thm:weakquot} and the preceding
remark $r$ is a weak* homeomorphic surjective complete isometry
with inverse extending $q_0$. Since $r(g\Phi(x))=g\cdot\fE_X(x)$,
this identifies $(W,\Phi)$ with $(X_G^{\mathsf{w}},\fE_X)$.
For $\sigma\in\Aut_H(G)$ the map $g\Phi(x)\mapsto\sigma(g)\Phi(x)$
therefore extends to the weak* continuous surjective complete
isometry $w\mapsto r^{-1}(r(w)\circ\sigma^{-1})$.

Finally, if $[G:H]<\infty$ then $G$ is automatically amenable
since $H$ is abelian. Let $T$ be a transversal for $G/H$.
For any weak* standard dual $G$-ification $(W,\Phi)$ of $X$ we have
\[
 w=\sum_{t\in T}t\Phi(P_t(w)),\qquad
 P_t(w)=P(t^{-1}w),\qquad w\in W.
\]
Indeed, for $s,t\in T$ we have $P_t(s\Phi(x))=\delta_{ts}x$.
Thus the formula holds on the algebraic sum of the $s\Phi(X)$,
and hence on $W$ by weak* continuity since the sum is finite.
Consequently the coefficient maps separate points.
\end{proof}

One can prove the following weak* version of \cite[Corollary~4.5]{BA}.
We omit the details.

\begin{cor}\label{quotd}
Suppose that $G$ is amenable and that $Y$ is a weak* closed
$H$-invariant subspace of a central $H$-modular dual operator
space $X$. Then
\[
 X_G^{\mathsf{w}}/Y_G^{\mathsf{w}} \cong (X/Y)_G^{\mathsf{w}}
\]
completely isometrically and weak* homeomorphically.
\end{cor}

\section{Characterization of $G$-ified Spaces} \label{sec:characterization} 

As in \cite[Section 7]{BK} we now turn to the very natural and important question: given an admissible pair \((G,H)\) with 
$H\leq Z(G)$ and a $G$-modular operator space $Y$ that is $H$-central (that is,  $hy=yh$ for all $h\in H, y\in Y$) and $H$-ergodic, is there an ergodic central $H$-modular operator space $X$ such that $Y=X_G$?
Compare the classical imprimitivity theorem of Mackey \cite{Mack}. 
In the complexification case, a complex $C^*$-algebra $A$ is the complexification of a real $C^*$-algebra or real operator space precisely when it admits a conjugate-linear involutive $*$-automorphism, or equivalently a complex-linear involutive $*$-antiautomorphism \cite{Ros}. A celebrated result of Connes provides examples where this does not happen, as we discussed in \cite[Section 7]{BK}. 
We will prove that for certain pairs $H\leq G$, every $H$-central $H$-ergodic $G$-modular real operator space is the canonical $G$-ification of an $H$-modular real operator space.  

We next give a variant of \cite[Theorem~7.4]{BK}. We use
conditions (ii) and (iii) of \cite[Definition~7.2]{BK},
which we spell out below. We will not need the balancedness
assumption there. We recall that  $\Ad_g$ is the inner
automorphism of $G$ given by $\Ad_g(k)=gkg^{-1}$.

\begin{thm}\label{gif:recognition}
Let $G$ be a discrete amenable group, $H\le Z(G)$, and
suppose that $(G,H)$ is $\G$-admissible for some amenable
subgroup $\G$ of $\Aut_H(G)$ containing $\operatorname{Inn}(G)$.
Let $Y$ be a complete $G$-modular operator space, and suppose
that there is an action $\alpha$ of $\G$ on $Y$ by complete
isometries such that
\begin{align*}
\alpha_\sigma(gy)&=\sigma(g)\alpha_\sigma(y),
   \qquad \sigma\in\G,\ g\in G,\ y\in Y,\\
\alpha_{\Ad_g}(y)&=gyg^{-1},
   \qquad g\in G,\ y\in Y.
\end{align*}
Then the fixed point space
\[
X=Y^\G=\{y\in Y:\alpha_\sigma(y)=y
               \text{ for all }\sigma\in\G\}
\]
is a central $H$-modular operator space. Put
\[
Y_0=\overline{\operatorname{span}}\{gx:g\in G,\ x\in X\}.
\]
If $X$ is $H$-ergodically representable, then $Y_0\cong X_G$
completely isometrically as $G$-ifications of $X$. More precisely,
the map
\[
g\cdot\fE_X(x)\longmapsto gx,\qquad g\in G,\ x\in X,
\]
extends to a surjective complete isometry from $X_G$ onto $Y_0$
intertwining the left and right $G$-actions. It also intertwines
the canonical $\G$-action on $X_G$ with the restriction of
$\alpha$ to $Y_0$.

In particular, in this case $Y$ is the canonical $G$-ification
of $X$, via the inclusion of $X$ in $Y$, if and only if
$Y=\overline{\operatorname{span}}\,GX$.
\end{thm}

\begin{proof}
Since $\Ad_h$ is the identity for $h\in H$, we have
$hyh^{-1}=\alpha_{\Ad_h}(y)=y$ for $y\in Y$. Thus $Y$ is
$H$-central. If $x\in X$ then $gxg^{-1}=\alpha_{\Ad_g}(x)=x$
for $g\in G$, so that $X$ commutes with $G$. Also
$\alpha_\sigma(hx)=h\alpha_\sigma(x)=hx$ for $h\in H$ and
$\sigma\in\G$. Thus $X$ is a central $H$-modular operator
space and $Y_0$ is a $G$-submodule of $Y$.

Suppose now that $X$ is $H$-ergodically representable.
We use the argument in the proof of Theorem~\ref{thm:Gif-unq}.
Let $m$ be a right invariant mean on $\ell^\infty(\G)$, and
define $P:Y\to Y^{**}$ by
\[
\langle P(y),f\rangle=m_\sigma\,f(\alpha_\sigma(y)),
\qquad y\in Y,\ f\in Y^*.
\]
It is easy to see that $P$ is completely contractive.
We identify $Y$ with its canonical copy in $Y^{**}$ and
extend the left action of $C^*(H)$ to $Y^{**}$ by taking
second adjoints. Clearly $P$ fixes $X$ pointwise, and
$P\circ\alpha_\tau=P$ for $\tau\in\G$ by right invariance
of $m$. Also $P(hy)=hP(y)$ since
$\alpha_\sigma(hy)=h\alpha_\sigma(y)$ for $h\in H$,
$y\in Y$ and $\sigma\in\G$.

If $g\notin H$ and $h\in H$, choose $\tau\in\G$ with
$\tau(g)=gh$. Then for $x\in X$ we have
\[
P(gx)=P(\alpha_\tau(gx))=P(ghx)=P(hgx)=hP(gx).
\]
Thus $JP(gx)=(0)$, where $J$ is the kernel of the trivial
character of $C^*(H)$, that is, the closed linear span of
the $1-u_h$ for $h\in H$. Let $(e_t)$ be a positive
contractive approximate identity for $J$. As in the proof
of Theorem~\ref{thm:Gif-unq}, the $H$-ergodic representability
of $X$ implies that
\[
\|x\|=\sup_t\|e_tx\|,\qquad x\in X,
\]
and similarly at all matrix levels.

Let $(g_j)$ be our usual set of coset representatives for
$G/H$, with $g_1=e$. If $y=\sum_j g_jx_j$ is a finite sum
with $x_j\in X$, then
\[
e_tP(y)=\sum_j e_tP(g_jx_j)=e_tx_1.
\]
Consequently $\|x_1\|\leq\|y\|$, and similarly at all
matrix levels. Thus the map $\sum_j g_jx_j\mapsto\nobreak x_1$
is well defined and extends to a completely contractive
projection of $Y_0$ onto $X$ annihilating $gX$ for $g\notin H$.

By the observation following Definition~\ref{def:abs-Gif},
$Y_0$, together with the inclusion of $X$ in $Y_0$, is a
standard abstract $G$-ification of $X$. Hence by
\cite[Theorem~4.4]{BA} the map in the statement
extends to a surjective completely isometric $G$-bimodule
map from $X_G$ onto $Y_0$. That this map also intertwines
the $\G$-actions follows from the fact that
\[
\alpha_\sigma(gx)=\sigma(g)x,\qquad
   \sigma\in\G,\ g\in G,\ x\in X.
\]
The last assertion is now clear.
\end{proof}

{\bf Remark.} In connection with \cite[Remark~7.3]{BK},
note that the two conditions on $\alpha$ in the statement
of Theorem~\ref{gif:recognition} alone imply that
\[
\alpha_\sigma(yg)=\alpha_\sigma(y)\sigma(g),
\qquad \sigma\in\G,\ g\in G, y\in Y.
\]
Indeed, for $k\in G$ we have
\[
(\sigma\circ\Ad_g)(k)=\sigma(gkg^{-1})
=\sigma(g)\sigma(k)\sigma(g)^{-1}
=(\Ad_{\sigma(g)}\circ\sigma)(k).
\]
Since $\alpha$ is an action of $\G$ on $Y$, it follows that
$$\alpha_\sigma(gyg^{-1})
=\alpha_\sigma(\alpha_{\Ad_g}(y)) =\alpha_{\sigma\circ\Ad_g}(y)  =\alpha_{\Ad_{\sigma(g)}\circ\sigma}(y) =\alpha_{\Ad_{\sigma(g)}}(\alpha_\sigma(y))$$ which equals 
$\sigma(g)\alpha_\sigma(y)\sigma(g)^{-1}.$ On the other hand, by the first condition on $\alpha$,
$\alpha_\sigma(gyg^{-1})=\sigma(g)\alpha_\sigma(yg^{-1}).$  
Cancelling $\sigma(g)$ and replacing $g$ by $g^{-1}$
gives the desired assertion.

\bigskip

To obtain the remaining results we assume that $(G,H)$ is
$\operatorname{Inn}(G)$-admissible. Note that by definition
this means that for every $g\in G\setminus H$ we have
\[
H\subseteq \{g^{-1}kgk^{-1}:k\in G\},
\]
or equivalently, multiplying on the left by $g$,
\[
gH\subseteq \{kgk^{-1}:k\in G\}=g^G.
\]
Thus every element of $gH$ is conjugate to $g$. In particular, if $H\ne\{e\}$ then necessarily $H=Z(G)$,
since a central element is conjugate only to itself.
It turns out that such pairs have been well studied under the name (central)
{\em Camina pairs}. There is a substantial literature
devoted to precisely this condition (see e.g.\ \cite{Lewis}).
In particular, if such a group $G$ is finite and $\{ e \} \neq H \neq G$, then $G$ is
necessarily a $p$-group for some prime $p$, and $H$ is
elementary abelian.
One can in fact show that every nontrivial countable abelian
group $H$ occurs as the center of a countably infinite
discrete amenable group $G$ for which $(G,H)$ is
inner-admissible.  We omit the proof. 

\begin{cor}\label{gif:innerrecognition}
Let $G$ be a discrete amenable group, $H\le Z(G)$, and suppose
that $(G,H)$ is $\operatorname{Inn}(G)$-admissible. Let $Y$ be
a complete $H$-central $G$-modular operator space and set
\[
 X=\{y\in Y:gy=yg\text{ for all }g\in G\}.
\]
If $X$ is $H$-ergodically representable then
$Y_0=\overline{\operatorname{span}}\,GX$ is the canonical
$G$-ification of $X$. Moreover, in this case $Y$, with its given
$G$-actions, is a $G$-ification of some central $H$-modular
operator space if and only if $Y=Y_0$.
If $H$ is finite and $Y$ is $H$-ergodic, the hypothesis on
$X$ is automatic.
\end{cor}

\begin{proof}
Since $X$ commutes with $G$  we see that  $Y_0$ is a $G$-submodule of $Y$.
Also, $Z(G)$ commutes with $Y_0$. Hence we have a
well-defined action of $\operatorname{Inn}(G)$ on $Y_0$ by
complete isometries given by
\[
 \alpha_{\Ad_s}(y)=sys^{-1},\qquad s\in G,\ y\in Y_0.
\]
Indeed if $\Ad_s=\Ad_t$ then $t^{-1}s\in Z(G)$, so that
$sys^{-1}=tyt^{-1}$. 
For $g,s\in G$ and $y\in Y_0$,
\[
 \alpha_{\Ad_s}(gy)=(sgs^{-1})\alpha_{\Ad_s}(y).
\]
An element $y\in Y_0$ is fixed by this action of $\operatorname{Inn}(G)$  if and only if
$sys^{-1}=y$ for all $s\in G$, that is, if and only if $y$
commutes with $G$. Since $X \subseteq Y_0$, we have
\[
 Y_0^{\operatorname{Inn}(G)}=Y_0\cap X=X.
\]
Now  $\operatorname{Inn}(G)\cong G/Z(G)$
is amenable, being a quotient of the amenable group $G$. Thus if $X$ is
$H$-ergodically representable, Theorem~\ref{gif:recognition}
applied to $Y_0$ gives the first assertion, since the
$G$-translates of $X$ span a dense subspace of $Y_0$.

Suppose that a closed $G$-submodule $W$ of $Y$ is a
$G$-ification $(W,\Phi)$ of a central $H$-modular operator
space $U$. By Definition~\ref{def:abs-Gif}, $g\Phi(u)=\Phi(u)g$
for all $u\in U$ and $g\in G$. Thus $\Phi(U)\subseteq X$, and
by the same definition
\[
 W=\overline{\operatorname{span}}\,G\Phi(U)
 \subseteq\overline{\operatorname{span}}\,GX=Y_0.
\]
In particular, if $Y$ is a $G$-ification of some such $U$, we
may take $W=Y$ above, giving $Y\subseteq Y_0\subseteq Y$.
Conversely, if $Y=Y_0$ then by the first assertion $Y$ is the
canonical $G$-ification of $X$ itself.

Finally, if $Y$ is $H$-ergodic then $X^H\subseteq Y^H=(0)$.
Thus if $H$ is finite, Proposition~\ref{gif:ergrep} gives the
last assertion.
\end{proof}

Thus if $X$ is $H$-ergodically representable, $Y_0$ is the
largest closed $G$-submodule of $Y$ which is a $G$-ification.
For finite groups we obtain the following version of
\cite[Theorem~7.5]{BK} for $H$-central spaces, with
$\operatorname{Inn}(G)$-admissibility in place of balancedness.

\begin{cor}\label{gif:finiteinner}
Let $G$ be a finite group, $H\le Z(G)$, and suppose that
$(G,H)$ is $\operatorname{Inn}(G)$-admissible. Then every
complete $H$-central $H$-ergodic $G$-modular operator space $Y$
is the canonical $G$-ification of
\[
 X=\{y\in Y:gy=yg\text{ for all }g\in G\}.
\]
\end{cor}

\begin{proof}
By Corollary~\ref{gif:innerrecognition} it suffices to show
that $GX$ spans $Y$. Let $T$ be a transversal for $G/H$
containing $e$, and set $m=|G/H|$. For $y\in Y$ and $g\in G$ put
\[
 E(y)=\frac1m\sum_{t\in T}tyt^{-1},\qquad
 A_g y=\frac1m\sum_{t\in T}(tgt^{-1})y.
\]
Both sums are independent of the choice of representatives, using the centrality conditions.
Thus $E(Y)\subseteq X$.

If $g\notin H$ and $h\in H$, then by centrality of $H$ we have
\[
 h(A_g y)=\frac1m\sum_{t\in T}(htgt^{-1})y
         =\frac1m\sum_{t\in T}\bigl(t(gh)t^{-1}\bigr)y
         =A_{gh}y.
\]
On the other hand, by $\operatorname{Inn}(G)$-admissibility
there exists $r\in G$ with $gh=rgr^{-1}$. Hence
\[
 A_{gh}y=\frac1m\sum_{t\in T}\bigl((tr)g(tr)^{-1}\bigr)y=A_g y,
\]
since right multiplication by $rH$ permutes $G/H$, so that
$Tr$ is again a transversal. Thus $h(A_g y)=A_g y$ for every
$h\in H$, and hence $A_g y=0$ by the $H$-ergodicity of $Y$.

Finally, for $y\in Y$ we have that  $$\sum_{s\in T}sE(s^{-1}y) = 
\frac1m\sum_{s,t\in T}(sts^{-1})yt^{-1}
 =\sum_{t\in T}(A_t y)t^{-1} = y.$$  This shows that $GX$ spans $Y$. 
\end{proof}

{\bf Remark.} The results of this section have weak* variants
for $G$-modular dual operator spaces $Y$,
assuming also in Theorem~\ref{gif:recognition} that the
$\alpha_\sigma$ are weak* continuous. In that theorem let
$X=Y^\G$ be $H$-ergodically representable, and put
$Y_0=\overline{\operatorname{span}}^{w*} GX$. Then $X$ is
weak* closed, and $Y_0$ is a weak* $\G$-reasonable abstract
dual $G$-ification of $X$. Indeed the directness of the sum
of the $g_jX$ follows from Theorem~\ref{gif:recognition}
applied to the norm closed span of $GX$, and weak*
$\G$-reasonableness follows from
$\alpha_\sigma(gx)=\sigma(g)x$ for $x\in X$, $g\in G$.

Similarly in Corollary~\ref{gif:innerrecognition}, with $X$
as defined there and $H$-ergodically representable, $Y_0$
as above is an abstract dual $G$-ification of $X$. Indeed
the argument in the proof of that corollary gives a weak*
continuous action of $\operatorname{Inn}(G)$ on $Y_0$ with
fixed point space $X$. Thus the weak* variant of
Theorem~\ref{gif:recognition} just proved, applied to $Y_0$
with $\G=\operatorname{Inn}(G)$, gives the desired assertion.
Moreover if a weak* closed $G$-submodule $W$ of $Y$ is
a dual $G$-ification $(W,\Phi)$ of some $U$, then
$\Phi(U)\subseteq X$ since $\Phi(U)$ commutes with $G$.
Hence $W=\overline{\operatorname{span}}^{w*}G\Phi(U)
\subseteq Y_0$. Thus $Y$ is a dual
$G$-ification of some central $H$-modular dual operator
space if and only if $Y=Y_0$.

If $[G:H]<\infty$ then in both results $Y_0$ is the
canonical weak* $G$-ification of $X$. Indeed in this case
$X_G^{\mathsf{w}}=X_G=X_G^{\mathsf{f}}$, and the complete isometry
\[
 X_G\to Y,\qquad \Psi\longmapsto\sum_j g_j\Psi(g_j),
\]
in Theorem~\ref{gif:recognition} is weak* continuous since
$\Psi\mapsto\Psi(g_j)$ is weak* continuous, being the
$(j,1)$-entry of the matrix in Lemma~\ref{mfgd}, and the
left $G$-action on $Y$ is weak* continuous.
Thus its range is weak* closed and hence
equals $Y_0$. In particular Corollary~\ref{gif:finiteinner}
holds in the weak* setting too, since the averaging argument
in its proof gives $Y=\operatorname{span}\,GX$.

\section{The Extended Module Action} \label{sec:module} 
Let $G$ be discrete, $H\le Z(G)$, and let $X$ be a nonzero central
$H$-modular operator space.  As in   \cite[Section~2.1.1]{BK}, consider
the algebraic spans of the left and right representations on $X_G^{\mathsf{f}}$.
On the completion $X_G$ we write
\[
\begin{aligned}
\mathcal G^\ell
 &=\overline{\operatorname{span}}\{\pi_X(g):g\in G\},\\
\mathcal G^r
 &=\overline{\operatorname{span}}\{\pi_X^r(g):g\in G\},
\end{aligned}
\]
where the closures are taken in $CB(X_G)$. We give $\mathcal G^r$
the reversed product. Then $X_G$ is a
$\mathcal G^\ell$-$\mathcal G^r$-bimodule under the actions
$a\cdot\varphi=a(\varphi)$ and $\varphi\cdot b=b(\varphi)$.
Recall that $(\pi_X^r(g)\varphi)(k)=\varphi(kg)$ for $g,k\in G$,
so that $\varphi\cdot g=\pi_X^r(g^{-1})\varphi$. 

Let $\alpha$ and $D$ be as in \cite[Subsection~4.2]{BA},
and put $w_g=g\cdot\fE_D(1_D)$ for $g\in G$. 
We call $D_G$ the acting $C^*$-algebra of $X_G$.
As in   \cite[Section~2.1.1]{BK},  the unitary representation $g\mapsto w_g$ induces a $*$-homomorphism
$\eta:C^*(G)\to D_G$. Since $w_h=\mathfrak E_D(\alpha(u_h))$ for
$h\in H$, the range of $\eta$ contains $\mathfrak E_D(D)$ and all
its $G$-translates. Hence $\eta$ is surjective.

\begin{thm}\label{thm:actingalgebra}
With their natural involutions and the norms inherited from
$B(X_G)$, the algebras $\cG^\ell$ and $\cG^r$ are $C^*$-algebras
$*$-isomorphic to $D_G$. These isomorphisms are completely
isometric for the operator space structures inherited from
$CB(X_G)$. Moreover $X_G$ is an operator bimodule over $D_G$,
or equivalently an operator $\cG^\ell$-$\cG^r$-bimodule. 
\end{thm}

\begin{proof} Put $m=|G/H|$.
Choose a central $H$-modular representation of $X$, with $\theta$ factoring through a
faithful $*$-representation of $D$.  Thus $X_G$ and $D_G$ may be viewed as $G(X)$ and
$G(D)$ on the same Hilbert space. The $w_g$ act on $G(X)$ on
both sides by the given translations. Since they span a dense
subspace of $G(D)$, $G(X)$ may be viewed as a concrete  operator $G(D)$-bimodule.

By the theory of operator modules (see e.g.\ 4.6.6 in \cite{BLM},
with the modifications in \cite[Section 4]{BReal} in the real
case), the left action is implemented by a $*$-homomorphism
$\lambda:G(D)\to\mathcal A_\ell(G(X))$. The latter $C^*$-algebra
embeds isometrically in $B(G(X))$ and completely isometrically
in $CB(G(X))$ (see Proposition 4.3(5) in \cite{BReal}). If $b=[b_{ij}]\in G(D)$ and $\lambda(b)=0$, then
$b(I_m\otimes x)=0$ for every $x\in X$. Hence $b_{ij}x=0$ for
all $i,j$ and $x\in X$. Since $D\subseteq Z(X)$ acts faithfully
on $X$, we have $b=0$. Thus $\lambda$ is faithful and hence
completely isometric. Its range is $\cG^\ell$ since
$\lambda(w_g)=\pi_X(g)$.

Similarly the right action gives a faithful $*$-homomorphism
$\rho:D_G\to\mathcal A_r(X_G)$ with range $\cG^r$ and
$\rho(w_g)=\pi_X^r(g^{-1})$, using the reversed product on
$\cG^r$. Thus $J=\rho\circ\lambda^{-1}:\cG^\ell\to\cG^r$
is the completely isometric $*$-isomorphism taking $\pi_X(g)$
to $\pi_X^r(g^{-1})$. 
\end{proof}

A left-$G$-modular representation $(\pi,\rho,\cK)$ of the operator space $G$-ification $X_G$ is said to be \emph{$H$-monic} if, for any $a\in C^*_\pi(H)$, $a\rho(\EX(X))=0$ implies $a=0$.

\begin{theorem}\label{thm:monic} 
Let $(\pi,\rho,\cK)$ be a left-$G$-modular representation of
$X_G$. The assignment $\pi(g)\mapsto\pi_X(g)$ induces a surjective
$*$-homomorphism $q:C^*_\pi(G)\to\cG^\ell$. If $q$ is one-to-one,
then $(\pi,\rho,\cK)$ is $H$-monic. The converse holds if $G$ is
amenable.
\end{theorem}

\begin{proof}
For $b\in C^*_\pi(G)$ the map
$y\mapsto\rho^{-1}(b\rho(y))$ is well defined on $X_G$ and has
completely bounded norm at most $\|b\|$. On the span of $\pi(G)$
this gives the prescribed $*$-homomorphism into $\cG^\ell$.
Its extension $q$ is onto since its range is closed and contains
the generators.

Identify $\cG^\ell$ with $D_G$ by Theorem~\ref{thm:actingalgebra}, and $D$ with its canonical copy in $D_G$. Then
 $q_H= q_{\big| {C^*_{\pi}(H)}}$ maps onto $D$, 
since $q_H(\pi(h))=\alpha(u_h)$ for $h\in H$. Moreover, for $a\in C^*_\pi(H)$ and $x\in X$ we have $a\rho(\fE_X(x))=\rho(\fE_X(q_H(a)x)).$ Indeed this is clear for $a=\pi(h)$, and follows in general by linearity and continuity. Since $D$ acts faithfully on $X$, it follows that $\ker q_H=\{ a\in C^*_\pi(H):a\rho(\fE_X(X))=0 \}.$ Thus $q_H$ is one-to-one if and only if the representation is $H$-monic.  Since $q_H$ is a restriction of $q$, this proves the first implication.

If the representation is $H$-monic, embed $D$ by $j=q_H^{-1}$.
This intertwines $H$ since $q(\pi(h))=w_h=\fE_D(\alpha(u_h))$.
Let $P_D:D_G\to D$ be evaluation at $e$. Then $L=P_Dq$ is
completely contractive, $Lj=I_D$, and $L(\pi(g)j(d))=0$ for
$g\notin H$. Since $j(D)$ is central and its translates span
densely, $C^*_\pi(G)$ is a standard $G$-ification of $D$ by the
observation following Definition~\ref{def:abs-Gif}. Since $q(\pi(g)j(d))=w_g\fE_D(d)$ for $g\in G$ and
$d\in D$, it follows from \cite[Theorem~4.4]{BA} 
that $q$ is a complete isometry if $G$ is amenable. \end{proof}

{\bf Remark.} Lemma~6.6 in \cite{BK} is valid for arbitrary
discrete $G$, without any amenability assumption, provided
that $p$ is taken to be the largest projection in $\pi(H)''$
such that $\rho(\fE_X(X))p=0$. We omit the proof.

We also obtain the following analogue of
\cite[Corollary~6.7]{BK}. For every finitely supported family of scalars $(c_g)_{g\in G}$,
put $a=\sum_{g\in G}c_g\pi_X(g)\in\cG^\ell$. Then
$\| a \|_{\cG^\ell}=\inf_{(\pi,\rho,\cK)}\left\lVert\sum_{g\in G}c_g\pi(g)\right\rVert,$ 
where the infimum is taken over all left-$G$-modular representations $(\pi,\rho,\cK)$ of the operator space $G$-ification $X_G$ such that $\pi(H)$ and $\rho(X_G)$ commute. This infimum is in fact achieved.
Indeed to see this note that contractivity of the map $q$ in Theorem~\ref{thm:monic} gives
the inequality $\leq$. In the canonical representation used
in the proof of Theorem~\ref{thm:actingalgebra}, $\pi_{\cH}(H)$
commutes with $I(X_G)$ and $C^*_{\pi_{\cH}}(G)$ is the faithful
copy of $D_G$ acting on $\cH_G$. Thus equality is attained in
this representation.

\bigskip

{\bf The weak* case.} We use here the terminology of
Definition~\ref{def:modulard} and the notation of
Subsection~\ref{mrepd}.
Let $X$ be a nonzero central $H$-modular dual operator space.
Let $M$ be the weak* closure of $D$ in $Z(X)$, that is, the
range of the normal extension of $\alpha$ to $W^*(H)$. As before
$h\cdot d=\alpha(u_h)d$ for $h\in H$, $d\in M$. Put
\[
 Y=X_G^{\mathsf{w}},\qquad N=M_G^{\mathsf{w}},\qquad
 v_g=g\cdot\fE_M(1_M),\quad g\in G.
\]
We call $N$ the acting von Neumann algebra of $Y$. Since
$v_h=\fE_M(\alpha(u_h))$ for $h\in H$, the $v_g$ span a weak*
dense subspace of $N$.

Note that $X$ is $H$-ergodic if and only if $M$ is.
Indeed let $p\in W^*(H)$ be the support projection of the
trivial character $\chi$. If $x\in X^H$, then
\[
 \alpha(u_h)x=x=\chi(u_h)x,\qquad h\in H.
\]
Hence, by linearity and weak* continuity,
\[
 \alpha(a)x=\chi(a)x,\qquad a\in W^*(H),
\]
since the linear span of the $u_h$ is weak* dense in $W^*(H)$.
Taking $a=p$ gives $\alpha(p)x=\chi(p)x=x$, so that
$X^H\subseteq\alpha(p)X$. The reverse inclusion follows
immediately from $u_hp=p$ for every $h\in H$. Thus
$X^H=\alpha(p)X$ and similarly $M^H=\alpha(p)M$.
Since $\alpha(p)\in M\subseteq Z(X)$, each of these spaces
is zero precisely when $\alpha(p)=0$.
Also the normal $*$-homomorphism $W^*(G)\to N$ taking $u_g$
to $v_g$ is surjective since its range is weak* closed.
Thus $N$ is a central summand of $W^*(G)=C^*(G)^{**}$, and so
is injective if $G$ is amenable since $C^*(G)$ is then nuclear.
We identify $M$ with $\fE_M(M)\subseteq Z(N)$.

We define $\cG_\ell^{\mathsf{w}}$ and $\cG_r^{\mathsf{w}}$ as at the beginning of this
section, taking weak* closures in $CB(Y)$ and again giving
$\cG_r^{\mathsf{w}}$ the reversed product.

\begin{thm}\label{thm:actingalgebrad}
With their natural involutions and the norms inherited from
$B(Y)$, the algebras $\cG_\ell^{\mathsf{w}}$ and $\cG_r^{\mathsf{w}}$ are $W^*$-algebras.
The maps
\[
 v_g\mapsto\pi_X(g),\qquad v_g\mapsto\pi_X^r(g^{-1}),\qquad g\in G,
\]
extend to weak* homeomorphic $*$-isomorphisms of $N$ onto
$\cG_\ell^{\mathsf{w}}$ and $\cG_r^{\mathsf{w}}$, respectively. These isomorphisms are
completely isometric for the operator space structures inherited
from $CB(Y)$. Moreover $Y$ is a normal dual operator $N$-bimodule,
or equivalently a normal dual operator $\cG_\ell^{\mathsf{w}}$-$\cG_r^{\mathsf{w}}$-bimodule.
\end{thm}

\begin{proof}
Indeed, as in the proof of
Proposition~\ref{gif:ergrep}, we may choose a central $H$-modular
$W^*$-representation of $X$ with $\theta$ factoring through a
faithful normal $*$-representation of $M$. Thus by
Lemma~\ref{mfgd} and Corollary~\ref{csmcd}, $Y$ and $N$ may be
viewed as $G^{\mathsf{w}}(X)$ and $G^{\mathsf{w}}(M)$ on the same Hilbert space.
The proof of Theorem~\ref{thm:actingalgebra} now applies, using
the separate weak* continuity of multiplication. In particular,
faithfulness on either side follows as before by applying the
action to $I_m\otimes x$ for $x\in X$. The two maps
from $N$ into $CB(Y)$ are weak* continuous since the functionals
$T\mapsto\omega(Ty)$, for $y\in Y$, $\omega\in Y_*$, span a norm
dense subspace of the predual of $CB(Y)$. Being isometries,
they have weak* closed ranges.
\end{proof}

We write $W^*_\pi(G)=\pi(G)''$, and similarly for $H$.
A left-$G$-modular $W^*$-representation $(\pi,\rho,\cK)$ of $Y$
is said to be \emph{weak* $H$-monic} if, for any $a\in W^*_\pi(H)$,
$a\rho(\EX(X))=0$ implies $a=0$.

\begin{thm}\label{thm:monicd}
Let $(\pi,\rho,\cK)$ be a left-$G$-modular $W^*$-representation
of $Y$. There is a unique surjective normal $*$-homomorphism
\[
 q:W^*_\pi(G)\to N,\qquad q(\pi(g))=v_g,\quad g\in G.
\]
If $q$ is one-to-one, then $(\pi,\rho,\cK)$ is weak* $H$-monic.

If the representation is weak* $H$-monic, then there is a normal
conditional expectation $E_\pi$ of $W^*_\pi(G)$ onto $W^*_\pi(H)$
annihilating $\pi(G\setminus H)$, and $q$ is one-to-one if and
only if $E_\pi$ is faithful.
\end{thm}

\begin{proof}
Write $\pi$ and $\eta$ for the normal representations of $W^*(G)$
associated with $g\mapsto\pi(g)$ and $g\mapsto v_g$, respectively.
For $a\in W^*(G)$ and $y\in Y$ we have
\[
 \pi(a)\rho(y)=\rho(\eta(a)y).
\]
Indeed this is clear for $a=u_g$, and follows in general by
linearity and weak* continuity. Since $N$ acts faithfully on $Y$,
$\ker\pi\subseteq\ker\eta$. Thus $\eta=q\pi$ for a surjective
normal $*$-homomorphism $q$ as stated, and
\[
 \ker q=\{b\in W^*_\pi(G):b\rho(Y)=0\}.
\]
Indeed, to see that $q$ is normal, write
$\ker\pi=(1-z)W^*(G)$ for a central projection $z$ in
$W^*(G)$. Then $\pi|_{zW^*(G)}$ is a $*$-isomorphism
onto $W^*_\pi(G)$, and so has a normal inverse. Hence
$q=\eta\circ(\pi|_{zW^*(G)})^{-1}$ is normal.

Identify $M$ with its canonical copy in $N$. Then
$q_H=q|_{W^*_\pi(H)}$ maps onto $M$, and as in the proof of
Theorem~\ref{thm:monic},
\[
 \ker q_H=\{a\in W^*_\pi(H):a\rho(\fE_X(X))=0\}.
\]
Thus $q_H$ is one-to-one if and only if the representation is
weak* $H$-monic. This proves the first implication.

If the representation is weak* $H$-monic, embed $M$ by
$j=q_H^{-1}$. Let $P_M:N\to M$ be evaluation at $e$. Then
$E_\pi=jP_Mq$ is the required normal conditional expectation.
Indeed it fixes $j(M)$ and annihilates $\pi(g)j(M)$ for
$g\notin H$. Now $P_M$ is faithful. Indeed by Lemma~\ref{mfgd} all the
diagonal entries of the matrix corresponding to $T\in N$
are $\Psi_T(e)=P_M(T)$. Also a positive operator matrix
with zero diagonal is zero. Since $j$ is one-to-one,
it follows that $E_\pi$ is faithful if and only if $q$ is
one-to-one.
\end{proof}

\begin{cor}\label{cor:monicindex}
Let $G$ be discrete and $H\le Z(G)$. Then $[G:H]<\infty$ if
and only if $q$ is one-to-one for every nonzero central
$H$-modular dual operator space $X$ and every weak* $H$-monic
left-$G$-modular $W^*$-representation of $X_G^{\mathsf{w}}$.
\end{cor}

\begin{proof}
Suppose that $[G:H]<\infty$ and the representation is weak*
$H$-monic. As in the proof of Theorem~\ref{thm:monicd},
$j=q_H^{-1}$ identifies $M$ with the central subalgebra
$W^*_\pi(H)$, and $E_\pi=jP_Mq$ annihilates $\pi(g)j(M)$ for
$g\notin H$. Thus $(W^*_\pi(G),j)$ is a weak* standard dual
$G$-ification of $M$ by the observation after
Definition~\ref{def:abs-Gifd} with $L=P_Mq$.
Since $q(\pi(g)j(d))=v_g\fE_M(d)$ for $g\in G$, $d\in M$,
$q$ is the canonical map onto $M_G^{\mathsf{w}}$ and is
one-to-one by Corollary~\ref{cor:weakstandardunique}.
We suppress the one-paragraph proof of the converse. 
\end{proof}

{\bf Remark.} Thus the weak* analogue of the converse in
Theorem~\ref{thm:monic} can fail even for $G=\bZ$ and $H=\{e\}$.
For amenable $G$, weak* $H$-monicity does imply that $q$ is
one-to-one on $C^*_\pi(G)$. Indeed, since
$C^*_\pi(H)\subseteq W^*_\pi(H)$, the restriction of $\rho$
to $X_G\subseteq Y$ gives an $H$-monic representation of
$X_G$ in the norm sense. Thus the assertion follows from
Theorem~\ref{thm:monic}, identifying $D_G$ with its canonical
copy in $N$.

The remark following Theorem~\ref{thm:monic} also has a weak*
variant which we omit here.

\section{Weak*  $G$-ifications and  weak* module tensor products} \label{mtpd} 

We write $C \bar{\otimes}^{\rm max} A$ for the maximal
(or universal) weak* tensor product of two von Neumann
algebras $C$ and $A$ in the sense of Wiersma
\cite[Proposition 2.4 and Definition 2.5]{Wiersma}.
For $W^*$-algebras $A$, $B$ and $C$, with specified normal
unital $*$-homomorphisms from $B$ into the centers of $A$
and $C$, we write $C \bar{\otimes}^{\rm max}_B A$ for the
quotient of $C \bar{\otimes}^{\rm max} A$ by the weak*
closed linear span of terms
\[
xb \otimes y - x \otimes by,
\qquad x \in C,\ b \in B,\ y \in A.
\]
That this weak* closed span is a two-sided ideal follows
immediately from the centrality assumption and the separate
weak* continuity of multiplication.

We have the following weak* analogue of
\cite[Theorem~4.1]{BA}.

\begin{thm} \label{unifCGifd}
Let $G$ be a discrete group, and let $H \leq Z(G)$.
Suppose that $A$ is a $W^*$-algebra which is also a
central $H$-modular dual operator space.
Then the largest (or universal) $W^*$-algebra
$G$-ification of $A$ is
\[
V = W^*(G) \bar{\otimes}^{\rm max}_{W^*(H)} A,
\]
with $\Pi(a) = 1 \otimes a$ for $a \in A$.
This $G$-ification is weak* standard and weak* reasonable.

More precisely, if $(W,\Phi)$ is any other
$W^*$-algebra $G$-ification of $A$, then there is a unique
surjective normal $*$-homomorphism $q : V \to W$ satisfying
\[
q(g \, \Pi(a)) = g \, \Phi(a),
\qquad g \in G,\ a \in A.
\]
\end{thm}

\begin{proof}
Let $\alpha:W^*(H)\to Z(A)$ be the canonical normal unital
$*$-homomorphism. As in the proof of \cite[Theorem~4.1]{BA},
we have a unitary representation $\pi$ of $G$ in $V$ given by
$\pi(g)=u_g\otimes 1_A$. Clearly $\Pi$ is a normal unital
$*$-homomorphism, its range commutes with $\pi(G)$, and its
$G$-translates span a weak* dense subspace of $V$. Also
$\pi(h)=\Pi(\alpha(u_h))\in Z(V)$ for $h\in H$, so that
$\Pi$ intertwines $H$.

Suppose that $(W,\Phi)$ is a $W^*$-algebra $G$-ification
of $A$, with associated normal unital $*$-homomorphism
$\rho:W^*(G)\to W$. Since $\rho$ and $\Phi$ have commuting
ranges, by the universal property of the maximal weak* tensor
product we have a normal $*$-homomorphism
\[
W^*(G)\bar{\otimes}^{\rm max} A\longrightarrow W,
\qquad c\otimes a\longmapsto\rho(c)\Phi(a).
\]
Indeed, to apply \cite[Proposition 2.4]{Wiersma} one may
first take the direct sum of the product representation
with a faithful spatial representation, and then compress
to the first summand.
Since $\rho(u_h)=\Phi(h1_A)=\Phi(\alpha(u_h))$ for $h\in H$,
we have $\rho|_{W^*(H)}=\Phi\circ\alpha$ by normality.
Thus the above map annihilates the balancing ideal, and hence
induces the desired normal $*$-homomorphism $q:V\to W$.
This is unique by weak* density, and is surjective since its
range is weak* closed.

Taking $W=A_G^{\mathsf{w}}$, and composing $q$ with evaluation at $e$,
we obtain a weak* continuous complete contraction $L:V\to A$
with
\[
L\Pi=I_A,\qquad L(\pi(g)\Pi(a))=0
\quad (g\notin H,\ a\in A).
\]
By the observation following Definition~\ref{def:abs-Gifd},
$(V,\Pi)$ is a weak* standard $W^*$-algebra $G$-ification
of $A$. It is weak* reasonable since every $\sigma\in\Aut_H(G)$
induces a normal $*$-automorphism of $W^*(G)$ fixing $W^*(H)$
pointwise, and hence also a normal $*$-automorphism of $V$.
\end{proof}

{\bf Remark.} Even for amenable $G$ there is little hope of
uniqueness of the weak* reasonable $G$-ification. Indeed if
$Q=G/H$ is infinite and $X=\bC$ with the trivial $H$-action,
then $W^*(Q)$ and $\lambda_Q(Q)''$ are both weak* standard
and weak* reasonable $G$-ifications of $X$, with $g\in G$
acting by the canonical unitary corresponding to $gH$.
The usual trace on $\lambda_Q(Q)''$ and its pullback to
$W^*(Q)$ give the required projections onto the scalars, and
every automorphism of $Q$ induces a normal $*$-automorphism
of each algebra. However, as $s$ tends to infinity in $Q$,
$\lambda_Q(s)\to 0$ weak*, whereas $u_s$ does not tend to
$0$ weak* in $W^*(Q)$, since the trivial character is normal
on $W^*(Q)$. Thus the correspondence
$\lambda_Q(s)\mapsto u_s$ has no weak* continuous extension.

This can happen even under the hypotheses of
Theorem~\ref{thm:Gif-unq}. Indeed take $H=\{\pm 1\}$,
$Q=\bigoplus_{j=1}^\infty\bZ_2$, $G=H\times Q$, and let
$X=\bC$ have the sign action of $H$. Clearly $G$ is amenable
and $X$ is $H$-ergodically representable. In the two algebras
above let $(\epsilon,s)$ act by $\epsilon u_s$ and
$\epsilon\lambda_Q(s)$, respectively. Every element of
$\Aut_H(G)$ has the form
\[
 (\epsilon,s)\longmapsto(\epsilon\chi(s),\beta(s)),
 \qquad \chi\in\operatorname{Hom}(Q,H),\quad
 \beta\in\operatorname{Aut}(Q).
\]
This again induces normal $*$-automorphisms of both algebras,
by universality in the first case and by conjugating by the
unitary $\delta_s\mapsto\chi(s)\delta_{\beta(s)}$ in the
second. The subgroup $\G$ obtained by taking $\beta=I_Q$
is abelian, and $(G,H)$ is $\G$-admissible since the
characters separate points of $Q$. Thus we have two distinct
weak* reasonable $G$-ifications, both weak* standard.

We next give a substitute for the uniqueness assertion in
\cite[Theorem~4.2(2)]{BA}. Note that we do not require amenability
here.

\begin{thm} \label{smallestCGifd}
Let $G$ be a discrete group, $H\leq Z(G)$, and let $A$ be
a $W^*$-algebra which is also a central $H$-modular dual
operator space. Then $A_G^{\mathsf{w}}$ is the smallest weak* standard
$W^*$-algebra $G$-ification of $A$. More precisely, if
$(W,\Phi)$ is any weak* standard $W^*$-algebra $G$-ification
of $A$, then there is a unique surjective normal
$*$-homomorphism $r:W\to A_G^{\mathsf{w}}$ satisfying
\[
r(g\Phi(a))=g\fE_A(a),\qquad g\in G,\ a\in A.
\]
Moreover, $r$ is one-to-one if and only if the canonical
normal conditional expectation of $W$ onto $\Phi(A)$ is
faithful. Thus $A_G^{\mathsf{w}}$ is the unique weak* standard
$W^*$-algebra $G$-ification of $A$ with faithful canonical
conditional expectation.
\end{thm}

\begin{proof}
This follows similarly to the remark following
\cite[Theorem~4.4]{BA}. Indeed the map $r$ in
Theorem~\ref{thm:weakquot} is a normal $*$-homomorphism,
since it is a $*$-homomorphism on the span of the
$g\Phi(a)$ and multiplication is separately weak*
continuous. Thus $r$ is surjective since its range is
weak* closed and weak* dense, and is clearly unique.

Writing $E_W$ and $E_0$ for the canonical normal conditional
expectations on $W$ and $A_G^{\mathsf{w}}$ respectively,
identifying their ranges with $A$, we have $E_W=E_0r$
by weak* density. Again $E_0$ is faithful as in the proof of
Theorem~\ref{thm:monicd}, and the last assertions follow.
\end{proof}

To apply Corollary~\ref{cor:weakstandardunique} to the balanced
tensor product, let $A$ be as in Theorem~\ref{unifCGifd} and
let $X$ be a weak* closed $H$-invariant subspace of $A$. Put
\[
 W_X=\overline{\operatorname{span}}^{\,w^*}
 \{u_g\otimes x:g\in G,\ x\in X\}
 \ \subseteq\ W^*(G)\bar{\otimes}^{\rm max}_{W^*(H)} A.
\]
Every central $H$-modular dual operator space occurs in this
way. Indeed, given a central $H$-modular $W^*$-representation
$(\theta,\rho,\cH)$ of $X$, take $A=\theta(H)'$ and identify
$X$ with $\rho(X)$.

With $\Phi(x)=1\otimes x$, the space $W_X$ is a weak* standard
dual $G$-ification of $X$. Indeed the canonical projection onto
the copy of $A$ restricts to a weak* continuous completely
contractive projection of $W_X$ onto $\Phi(X)$ annihilating
$g\Phi(X)$ for $g\notin H$. The map $r$ of
Theorem~\ref{smallestCGifd} restricts, by
Corollary~\ref{thm:Gif-map-isomw}, to the map
\[
 r_X:W_X\longrightarrow X_G^{\mathsf{w}},\qquad
 u_g\otimes x\longmapsto g\cdot\fE_X(x),
\]
of Theorem~\ref{thm:weakquot}. Thus
$\ker r_X=\bigcap_{g\in G}\ker P_g$. For amenable $G$,
Corollary~\ref{cor:weakstandardunique} shows that $r_X$ is
completely isometric on the norm closed span of the
$u_g\otimes x$. We ask when it is completely isometric on
all of $W_X$.

\begin{prop}\label{prop:finiteweak}
With $A$ and $X$ as above, if $[G:H]<\infty$ then
$r_X:W_X\to X_G^{\mathsf{w}}$ is a weak* homeomorphic
surjective complete isometry. In particular, taking $X=A$
gives a canonical normal $*$-isomorphism
\[
 W^*(G)\bar{\otimes}^{\rm max}_{W^*(H)} A
 \ \cong\ A_G^{\mathsf{w}}.
\]
\end{prop}

\begin{proof}
Apply the finite index case of Corollary~\ref{cor:weakstandardunique}
to the weak* standard dual $G$-ification $W_X$.
For $X=A$ the map $r_A$ is a normal $*$-homomorphism by
Theorem~\ref{smallestCGifd}.
\end{proof}

\bigskip

{\bf Remarks.}  1)\ We mention without proof that if $[G:H]=\infty$
then $\ker r_X\ne\{0\}$ for every nonzero $X$ as above.
Thus for each fixed nonzero $X$, uniqueness among all weak*
standard dual $G$-ifications is equivalent to $[G:H]<\infty$.
In the case $X=A\ne\{0\}$, Theorem~\ref{smallestCGifd} shows
that the canonical normal conditional expectation on
$W^*(G)\bar{\otimes}^{\rm max}_{W^*(H)} A$ is faithful if
and only if $[G:H]<\infty$.

\smallskip

2)\ For amenable $G$ we sketch an intrinsic
version of Theorem~\ref{unifCGifd} for a central $H$-modular dual
operator space $X$. By \cite[Theorem~4.6]{BA} we have
$X_G=C^*(G)\otimes^{\rm min}_{C^*(H)}X$. Put
\[
 F_X=\{f\in X_G^*:[x\mapsto f(g\cdot\fE_X(x))]\in X_*
                    \text{ for all }g\in G\},
 \qquad U_X=F_X^*.
\]
Thus the functionals in $F_X$ are normal on each translate of $X$.
Give $U_X=X_G^{**}/F_X^\perp$ the induced $G$-actions and write
$j(x)$ for the image of $\fE_X(x)$.

Then $(U_X,j)$ is weak* standard and is the {\em largest} dual
$G$-ification of $X$ in the following sense. For every dual
$G$-ification $(W,\Phi)$ the map $gj(x)\mapsto g\Phi(x)$
extends uniquely to a weak* continuous complete contraction
$U_X\to W$ with weak* dense range. The map from $U_X$ to the
{\em smallest} weak* standard dual $G$-ification $X_G^{\mathsf w}$
is a complete quotient map by Theorem~\ref{thm:weakquot}.
For $X\ne\{0\}$ this last map is one-to-one if and only if
$[G:H]<\infty$.  The map $(d,x)\mapsto d\cdot j(x)$ on $W^*(G)\times X$
is separately weak* continuous and balanced over $W^*(H)$.
For a von Neumann algebra $A$ as in Theorem~\ref{unifCGifd}
we recover
$U_A=W^*(G)\bar{\otimes}^{\rm max}_{W^*(H)}A$.

\begin{prop}[Frobenius reciprocity]\label{prop:frobenius}
Let $G$ be a discrete amenable group, $H\leq Z(G)$, and let $X$
be a real or complex central $H$-modular operator space. For a complete
$G$-modular operator space $Y$ over the same field put
\[
 C_Y(G)=\{y\in Y:gy=yg\text{ for all }g\in G\}.
\]
The subscripts $G\text{-}G$ and $H$ denote $G$-bimodule maps and
$H$-intertwiners, respectively. A superscript $\sigma$ indicates
weak* continuity.

{\rm (1)} Restriction to the canonical copy of $X$ gives a surjective
complete isometry
\[
 \operatorname{CB}_{G\text{-}G}(X_G,Y)
 \longrightarrow \operatorname{CB}_H(X,C_Y(G)),\qquad
 S\longmapsto S\circ\fE_X.
\]

{\rm (2)} Suppose that $X$ is a central $H$-modular dual operator space
and $Y$ is a $G$-modular dual operator space. With $U_X=F_X^*$ and
$j:X\to U_X$ as in the preceding remarks, restriction gives a
surjective complete isometry
\[
 \operatorname{CB}^{\sigma}_{G\text{-}G}(U_X,Y)
 \longrightarrow \operatorname{CB}^{\sigma}_H(X,C_Y(G)),\qquad
 S\longmapsto S\circ j.
\]
\end{prop}

\begin{proof}
Since $H$ is central, $C_Y(G)$ is $H$-invariant, and in (2) it is
weak* closed. A $G$-bimodule map carries the distinguished copy of
$X$ into $C_Y(G)$ and intertwines the $H$-actions. In both cases
restriction is completely contractive and is one-to-one since the
translates of this copy of $X$ span a dense subspace in the respective
topologies.

(1) Let $T:X\to C_Y(G)$ be a completely contractive $H$-intertwiner.
In $X_G\oplus_\infty Y$ with the diagonal actions put
\[
 i(x)=(\fE_X(x),T(x)),\qquad
 V=\overline{\operatorname{span}}\,G \,  i(X).
\]
Since $T$ is completely contractive and $\fE_X$ is completely
isometric, $i$ is completely isometric. Projecting onto the first
coordinate shows that the sum of the translates $g \, i(X)$ for distinct
cosets $gH$ is direct.
Also $i$ intertwines $H$ and $i(X)$ commutes with $G$. Thus
$(g i(x))k=(gk)i(x)$ for $g,k\in G$, so $V$ is a $G$-bimodule
on which the two $H$-actions agree. Hence $(V,i)$ is a $G$-ification
of $X$. By \cite[Theorem~4.3]{BA} there is a completely contractive
$G$-bimodule map $X_G\to V$ taking $g\cdot\fE_X(x)$ to $g \, i(x)$.
Projecting onto the second coordinate gives the desired extension
$\widetilde T : X_G \to Y$ with $\widetilde T(g\cdot\fE_X(x))=gT(x)$.

(2) Now let $T:X\to C_Y(G)$ be a weak* continuous completely
contractive $H$-intertwiner and let $\widetilde T$ be its extension
from (1). For $f\in Y_*$
and $g\in G$ the map $x\mapsto f(gT(x))$ is weak* continuous.
Thus $\widetilde T^*(Y_*)\subseteq F_X$ by the definition of $F_X$.
The adjoint of the resulting complete contraction $Y_*\to F_X$ is
a weak* continuous complete contraction $S:U_X\to Y$ satisfying
\[
 \langle S(gj(x)),f\rangle
 =(\widetilde T^*f)(g\cdot\fE_X(x))=f(gT(x)).
\]
Thus $S(gj(x))=gT(x)$. Since $j(x)$ and $T(x)$ commute with $G$,
both module identities follow on the generating span and hence on
$U_X$ by weak* continuity.

In both (1) and (2) scaling gives equality of the completely bounded norms.
Applying the argument to $M_n(Y)$ gives the same conclusion at every
matrix level, since $C_{M_n(Y)}(G)=M_n(C_Y(G))$.
\end{proof}

\medskip
\noindent{\bf Counterexample.}
In (2) we cannot in general replace $U_X$ by $X_G^{\mathsf w}$.
Take $G=\bZ$, $H=\{0\}$ and $X=Y=\bC$, with trivial $G$-actions
on $Y$. Since $X$ is finite dimensional,
$F_X=X_G^*$, so $U_X=X_G^{**}=W^*(\bZ)$. The identity map on $\bC$ extends
to the normal trivial character of $W^*(\bZ)$. On the other hand,
$X_G^{\mathsf w}={\mathcal L}(\bZ)$. A $G$-bimodule extension $S$ of the same
map would satisfy $S(\lambda(n))=S(n\cdot I)=1$ for every $n\in\bZ$.
This contradicts weak* continuity, since $\lambda(n)\to0$ weak*
as $|n|\to\infty$. Indeed the matrix coefficients of these unitaries
between finitely supported vectors eventually vanish, and the unitaries
are uniformly bounded.

\section{Algebraic injectivity}
\label{gif:alginj}

We study the canonical map from the algebraic balanced tensor
product into the completed balanced minimal tensor product.
For amenable $G$ this realizes $\Ind_H^G(X)$ as a norm dense
$G$-subspace of $X_G$. For dual $X$ as above, $X_G$ in turn
is weak* dense in $W_X$.

For a discrete amenable group
$G$ with central subgroup $H$ we first construct the
required approximations on $C^*(G)$.

The canonical conditional expectation $P_H:C^*(G)\to C^*(H)$
exists also in the real case. Indeed the complex conditional
expectation commutes with the canonical conjugations and hence
restricts to the real forms.

\begin{lemma} \label{exl} Let $G$ be a discrete amenable group with central subgroup $H$, and choose representatives \(g_j\) of the cosets for  $Q = G/H$ as usual. 
Then \(C^*(G)\) is  topologically \(Q\)-graded   in the sense of \cite[Definition 19.2]{Exel}, giving a Fell bundle with  fibers
$B_j=u_{g_j}C^*(H).$  Let \((F_i)\) be a left F{\o}lner net in \(Q\).
Define maps
\[
T_i(a)=\sum_j
\frac{|(g_j \, H)F_i\cap F_i|}{|F_i|}
u_{g_j} \, P_H(u_{g_j}^*a) .
\]
Then the $T_i$ are ucp \(C^*(H)\)-bimodule maps which converge
to the identity map pointwise.
\end{lemma}

\begin{proof}
That \(C^*(G)\) is topologically \(Q\)-graded follows from
\cite[Example 3.5, p. 310]{DKR} and the end of the proof of
Theorem 3.4 there (our full and reduced group \(C^*\)-algebras
coincide). It also follows immediately from
\cite[Theorem 19.1]{Exel}, using the canonical conditional
expectation \(P_H:C^*(G)\to C^*(H)\).

By \cite[Corollary 19.6]{Exel}, the associated
`Fourier coefficient operators' from $C^*(G)$ to $B_j$
are given by
\[
\mathcal F_j(a)=u_{g_j} P_H(u_{g_j}^*a)
= P_H(au_{g_j}^*)u_{g_j},
\qquad a\in C^*(G).
\]
Note that the sums defining $T_i$ are finite since the summands
are zero for \(g_j \, H\notin F_iF_i^{-1}\). We have
\[
T_i(u_{g_j}b)=
\frac{|(g_jH)F_i\cap F_i |}{|F_i |}u_{g_j}b
\]
for $b\in C^*(H).$
In particular the \(T_i\) are unital \(C^*(H)\)-bimodule maps.
The \(T_i\) are completely positive, as in the proof of
\cite[Lemma 20.3]{Exel}. (Indeed,
\(T_i=(\mathrm{id}\otimes\omega_{\xi_i})\circ\pi\), where
\(\pi:C^*(G)\to C^*(G)\otimes_{\min}C_r^*(Q)\) is the unital
$*$-homomorphism determined by
\(u_g\mapsto u_g\otimes\lambda_{gH}\), and
\(\omega_{\xi_i}\) is the vector state associated with
\(\xi_i=|F_i|^{-1/2}1_{F_i}\in\ell^2(Q)\). Here $\lambda$ is the left regular representation of $Q$.)
By the F{\o}lner condition we have that \(T_i(u_g)\to u_g\)
for every \(g\in G\), so that by contractivity and density
\(T_i(a)\to a\) in norm for every \(a\in C^*(G)\).
(We are essentially following
\cite[Theorem 20.7 and proof of Proposition 20.10]{Exel}
with the Ces\`aro net
\(a_i=|F_i|^{-1/2}1_{F_i}1_{C^*(H)}\).) 
\end{proof}

The following result is related to the algebraic injectivity
results of Magajna \cite[Lemma 1.1  and the preceding paragraph]{M1},
\cite[Lemma 3.2 and Corollary 3.3]{M2} and
\cite[Remark 2.1]{M3}, and to
Blanchard \cite[Proposition 3.1]{Blanchard}.

\begin{lemma} \label{pn} Suppose that $B$ is a unital $C^*$-subalgebra of a $C^*$-algebra $A$, and that $X$ is a left operator $B$-module.
Suppose that the identity map of \(A\) is a strong (i.e.\ pointwise) limit of maps of the form
\[
T(a)=\sum_{j=1}^m v_j\phi_j(a),
\]
where \(v_j\in A\) and
$\phi_j:A\longrightarrow B$ are completely bounded right \(B\)-module maps.
Suppose also that multiplication $B\otimes_{\min}X\longrightarrow X$ 
is bounded.  Then  the canonical map $A\otimes_B X\to A\otimes_B^{\min}X$ on the algebraic balanced tensor product  is one-to-one. 
In particular,  if $G$ is a discrete  amenable group with central subgroup $H$ then 
the canonical map $C^*(G) \otimes_{C^*(H)} X \to C^*(G) \otimes^{\rm min}_{C^*(H)} X$ is
one-to-one for any central  $H$-modular operator space $X$. 
\end{lemma} 

\begin{proof} Suppose
$z=\sum_{i=1}^n a_i\otimes_B x_i$ 
has image 0 in the completed tensor product.
Write
\[
a=[a_1\ \cdots\ a_n],\qquad
x=[x_1\ \cdots\ x_n]^t.
\]
Since the map $\phi_j \otimes I$ is bounded on the completed balanced minimal tensor product, we have
$\sum_i\phi_j(a_i)x_i=0.$  Consider the closed left ideal $L=\{R\in M_n(B):Rx=0\}$.
The preceding equality shows that the matrix with first
row $[\phi_j(a_1)\ \cdots\ \phi_j(a_n)]$ and all other
rows zero belongs to $L$. Hence
\[
[T(a_1)\ \cdots\ T(a_n)]\in M_{1,n}(A)L.
\]
Taking limits gives $a\in\overline{M_{1,n}(A)L}$. Since \(L\) has a contractive right approximate identity, we have $a = bR$ for some \(b\in M_{1,n}(A)\) and \(R\in L\)
by Cohen factorization. It follows that $$z
=\sum_{i,j}b_jR_{ji}\otimes_B x_i  =\sum_j b_j\otimes_B
       \left(\sum_iR_{ji}x_i\right)
=\sum_j b_j\otimes_B(Rx)_j
=0.$$
This proves the first assertion.  The final  assertion follows from this and Lemma \ref{exl}, since
multiplication $C^*(H) \otimes_{\min}X \longrightarrow X$ 
is contractive. 
Indeed, if $(\theta,\rho,\cH)$ is a central $H$-modular
representation of $X$, then the product map
$$
C^*(H)\otimes_{\rm min}\theta(H)'
= C^*(H)\otimes_{\rm max}\theta(H)'
\longrightarrow B(\cH), \qquad
b\otimes T \longmapsto \theta(b)T,
$$
is a $*$-homomorphism. Its restriction to
$C^*(H)\otimes_{\rm min}\rho(X)$ is the required map,
identifying $X$ with $\rho(X)$.
\end{proof} 

Thus by \cite[Theorem~4.6]{BA} the algebraic balanced
tensor product $C^*(G)\otimes_{C^*(H)}X$, which contains
the algebraic induced representation $\Ind_H^G(X)$,
may be viewed as a dense subspace of $X_G$.
 In particular, if $(\theta,\rho,\cH)$ is
a completely isometric central $H$-modular representation of
$X$ and $\cC=\theta(H)'$, then the canonical map
$C^*(G)\otimes_{C^*(H)}X \to
C^*(G)\otimes^{\rm min}_{C^*(H)}\cC$
is one-to-one. Indeed, under the identifications of \cite[Theorem~4.6]{BA}, this is the canonical map into $X_G$ 
followed by the inclusion $X_G \subseteq \cC_G$. 

\bigskip

{\bf Remark.} Suppose that $G$ is amenable and that $(W,\Phi)$
is a weak* standard dual $G$-ification of a central $H$-modular
dual operator space $X$. Then the norm closed linear span of
$G\Phi(X)$ in $W$ may be identified completely isometrically
with $X_G$. Indeed, restricting the projection in
Definition~\ref{def:abs-Gifd} to this subspace, we see that
it is a standard $G$-ification of $X$. Thus the assertion
follows from \cite[Theorem~4.4]{BA}.

In particular, if $A$ is a von Neumann algebra which is also
a central $H$-modular dual operator space, then we have
canonical inclusions
\[
\begin{aligned}
 C^*(G)\otimes_{C^*(H)} A
 &\subseteq C^*(G)\otimes^{\rm min}_{C^*(H)} A\\
 &= C^*(G)\otimes^{\rm max}_{C^*(H)} A\\
 &\subseteq W^*(G)\bar{\otimes}^{\rm max}_{W^*(H)} A.
\end{aligned}
\]
The first inclusion has norm dense range, and the last is a
$*$-monomorphism with weak* dense range. Indeed the first
inclusion follows from Lemma~\ref{pn}, and the equality from
the nuclearity of $C^*(G)$. By Theorem~\ref{unifCGifd} the
last space is a weak* standard $W^*$-algebra $G$-ification
of $A$. Since the $u_g\otimes a$ span a $*$-subalgebra,
its norm closure is a standard $C^*$-algebra $G$-ification
of $A$ by the same argument as above. The last inclusion
now follows from \cite[Theorem~4.2(2)]{BA}.

For $X$, $(\theta,\rho,\cH)$ and $\cC$ as in the paragraph
preceding this remark, take $A=\cC$. Composing the map in
that paragraph with the last inclusion above we see that
\[
 C^*(G)\otimes_{C^*(H)}X
 \longrightarrow W^*(G)\bar{\otimes}^{\rm max}_{W^*(H)}\cC,
 \qquad c\otimes x\longmapsto c\otimes\rho(x),
\]
is one-to-one.

Without the amenability assumption on $G$, the canonical map
\[
 C^*(G)\otimes^{\rm max}_{C^*(H)} A
 \longrightarrow
 W^*(G)\bar{\otimes}^{\rm max}_{W^*(H)} A
\]
need not be one-to-one, even when $H=\{e\}$.
We omit the proof.   

\section{Examples}  \label{Examples}

In addition to the examples in \cite{BA}, we have mentioned several examples earlier in the present paper.
Often this has been to illustrate the limits of a result, although because of space 
limitations we have usually  not taken the time to always
demonstrate that our resukts are sharp.  

\begin{example} \label{pauli}
We give an example in which the unique operator space
$G$-ification of $X$ has three different weak* closures.
Two are weak* standard and weak* reasonable, but the coefficient
maps separate points in only one of them. In the third the
commutant of $G$ is precisely the given copy of $X$, yet
there is no weak* continuous coefficient projection.

Let $G$ be the group generated by the Pauli matrices
\[
 X_j=\begin{bmatrix}0&1\\1&0\end{bmatrix},\qquad
 Z_j=\begin{bmatrix}1&0\\0&-1\end{bmatrix}
\]
in the $j$th tensor factor of the CAR algebra
$A=\bigotimes_{j=1}^\infty M_2(\bC)$, for $j\in\bN$.
Put $z=-1=(X_1Z_1)^2$, $H=\{1,z\}$, and let $X=\bC$ have
the sign action of $H$. For $n\geq 1$ let
$G_n=\langle X_1,Z_1,\ldots,X_n,Z_n\rangle$ and put
\[
 T_n=\left\{\prod_{j=1}^n X_j^{a_j}Z_j^{b_j}:
                 a_j,b_j\in\{0,1\}\right\}.
\]
Since $X_j^2=Z_j^2=1$, $X_jZ_j=-Z_jX_j$, and distinct tensor
factors commute, every word in these generators reduces to an
element of $T_n$ up to a sign. Thus $G_n=T_n\cup(-T_n)$ and
$|G_n|\leq 2\cdot 4^n$. Since $G=\bigcup_{n\geq 1}G_n$ is an
increasing union, every finite subset of $G$ lies in some $G_n$.
Hence $G$ is locally finite and therefore amenable.
The same relations show that every $g\notin H$ anticommutes
with some generator, and hence is conjugate to $-g$.
Thus $(G,H)$ is $\operatorname{Inn}(G)$-admissible.

The $2n$ matrices $X_1,Z_1,\ldots,X_n,Z_n$ generate the
$C^*$-subalgebra
\[
 A_n=\bigotimes_{j=1}^n M_2(\bC)\cong M_{2^n}(\bC)
\]
of $A$, where we take the identity in every tensor factor
after the $n$th. Indeed, in the $j$th factor the four matrices
$1,X_j,Z_j,X_jZ_j$ are orthonormal for the inner product
$\langle s,t\rangle=\operatorname{tr}_2(t^*s)$, where
$\operatorname{tr}_2$ is the normalized trace. Taking their
tensor products gives precisely the $4^n$ words in $T_n$,
which therefore form an orthonormal basis of $M_{2^n}(\bC)$
for the normalized trace. In particular, no two distinct elements of
$T_n$ differ by a sign, so $T_n$ contains exactly one
representative of each coset of $H$ in $G_n$.

Let $G$ act on $A$ by left and right multiplication. The two
actions of $H$ agree since $H$ consists of scalars, and
$\Phi:X\to A$, $\Phi(\lambda)=\lambda 1_A$, is a completely
isometric $H$-intertwiner whose range commutes with $G$.
Now $g\Phi(X)=\bC g$ for $g\in G$. Since $T_n\subseteq T_{n+1}$,
the union $T=\bigcup_n T_n$ is a transversal for $G/H$, and
\[
 \bigoplus_{t\in T}^{\mathsf{f}} t\Phi(X)
 =\bigcup_{n\geq 1}\Big(\bigoplus_{t\in T_n}\bC t\Big)
 =\bigcup_{n\geq 1} A_n.
\]
Indeed, any finite linear relation among the elements of $T$
is a relation among elements of a single $T_n$. Since the
union of the $A_n$ is norm dense in $A$, $(A,\Phi)$ is a
$G$-ification of $X$ by Definition~\ref{def:abs-Gif}.
Since $X$ is $H$-ergodically representable and $D=\bC$,
by Corollary~\ref{innerunique} we have
\[
 X_G=D_G\cong A.
\]

Let $\rho:C^*(G)\to A$ be the $*$-homomorphism determined by
$\rho(u_g)=g$. Since $z$ is a central involution,
$p=(1-u_z)/2$ is a central projection, and $\rho(p)=1_A$.
For each $n$ consider the finite-dimensional $*$-subalgebra
\[
 B_n=\operatorname{span}\{pu_g:g\in G_n\}\subseteq pC^*(G).
\]
Recall that $1\in T_n$ and $H=\{1,z\}$. Since
\[
 pu_1=p,\qquad pu_z=\tfrac12(1-u_z)u_z=\tfrac12(u_z-1)=-p,
\]
both $pu_1$ and $pu_z$ belong to the span of the $pu_t$ for $t\in T_n$.
More generally, every $g\in G_n$ has the form $t$ or $zt$ with
$t\in T_n$, and $pu_{zt}=pu_zu_t=-pu_t$. Hence
\[
 B_n=\operatorname{span}\{pu_t:t\in T_n\}.
\]
Since $\rho(pu_t)=t$ and $T_n$ is a basis of $A_n$, the $pu_t$
for $t\in T_n$ are linearly independent, and $\rho$ restricts
to a $*$-isomorphism of $B_n$ onto $A_n$. Thus $\rho$ maps
$\bigcup_n B_n$ isometrically onto $\bigcup_n A_n$. Since the
$G_n$ increase to $G$, we have
$\bigcup_n B_n=\operatorname{span}\{pu_g:g\in G\}$, which is
norm dense in $pC^*(G)$. Passing to the norm closures gives
\[
 pC^*(G)\cong A,\qquad pu_g\longmapsto g.
\]

Taking biduals gives $pW^*(G)\cong A^{**}$. This is the
universal $W^*$-algebra $G$-ification of $X$ by
Theorem~\ref{unifCGifd}. Indeed, balancing over $W^*(H)$
with the sign character imposes the single relation $u_z=-1$,
so we quotient $W^*(G)$ by $(1-p)W^*(G)$ since $1+u_z=2(1-p)$.

This also illustrates the construction in the last remark of
Section~\ref{mtpd}. For finite dimensional $X$ every functional
on $X$ is weak* continuous, so $F_X=X_G^*$ and $U_X=X_G^{**}$.
Here $X=\bC$ and $X_G\cong A$, giving $U_X\cong A^{**}$.

To identify the canonical weak* $G$-ification, let $\tau$ be the
product trace on $A$. If $g\notin H$ then $g$ is, up to sign,
a basis element of some $T_n$ orthogonal to $1$, so $\tau(g)=0$. Put
$R=\pi_\tau(A)''$, the hyperfinite $\mathrm{II}_1$ factor, and
write $\tau_R$ for its faithful normal trace. The translates
of $\bC 1$ span a weak* dense subspace of $R$, and
$b\mapsto\tau_R(b)1$ fixes $\bC 1$ and annihilates
$\pi_\tau(g)$ for $g\notin H$. Thus $R$ is weak* standard and
Theorem~\ref{smallestCGifd} gives
\[
 X_G^{\mathsf{w}}\cong R,\qquad
 r:A^{**}\longrightarrow R,\quad r(g)=\pi_\tau(g).
\]
Here $r$ is the normal extension of $\pi_\tau$. Since $\pi_\tau$
is isometric on each $A_n$, it is isometric on $A$.

That  $r$ cannot be one-to-one on $A^{**}$ is well known.  Indeed, let
$\pi:A\to B(\cK)$ be an irreducible representation. Its
normal extension $\widetilde\pi$ identifies a nonzero central
summand $qA^{**}$ with $B(\cK)$, so $\widetilde\pi(q)=I$. Since $R$ is a factor, $r(q)$ is $0$ or $1$.
If $r(q)=1$, then $r$ maps $qA^{**}$ onto $R$ and is faithful
there since $qA^{**}$ is a factor. This is impossible since
$qA^{**}$ is of type I and $R$ is of type $\mathrm{II}_1$.
Thus $r(q)=0$.
Identifying the scalars with $X$, the canonical expectation on
$A^{**}$ is $\widetilde\tau=\tau_R\circ r$, and
\[
 P_g(b)=\widetilde\tau(g^*b),\qquad
 \bigcap_{g\in G}\ker P_g=\ker r\supseteq qA^{**}\ne\{0\}.
\]
Indeed $r(b)(g)=P_g(b)$ by Theorem~\ref{thm:weakquot}.

Thus the norm closed span of the translates in both $A^{**}$
and $R$ is the unique $G$-ification $A$ of
Corollary~\ref{innerunique}. Both weak* closures are weak*
standard and weak* reasonable, yet in $A^{**}$ every coefficient
vanishes on an entire nonzero central summand. This shows why
Corollary~\ref{cor:weakstandardunique} requires the coefficient
maps to separate points for uniqueness. In
Theorem~\ref{smallestCGifd} the corresponding condition is
faithfulness of the canonical expectation. Since $[G_n:H]=4^n$, we have $[G:H]=\infty$.
Thus even with $H$ finite, local finiteness of $G$ cannot
replace the finite index hypothesis in the last assertion of
Corollary~\ref{cor:weakstandardunique}.

To recover the original $X$ by the commutant construction at
the end of Section~\ref{sec:characterization}, we pass to the
summand $qA^{**}\cong B(\cK)$. Indeed, since $G$ generates
$A^{**}$ as a von Neumann algebra, its commutant there is
$Z(A^{**})\supsetneqq\bC 1$ since it contains $q$.
In $B(\cK)$ we have $\pi(G)'=\bC I$ by irreducibility. Let $G$
act on $B(\cK)$ by left and right multiplication by the $\pi(g)$.
Since $\pi(z)=-I$, this space is $H$-central and $H$-ergodic.
As
\[
 \overline{\operatorname{span}}^{\,w^*}\pi(G)=\pi(A)''=B(\cK),
\]
the weak* version of Corollary~\ref{gif:innerrecognition}
gives $B(\cK)$ as a dual $G$-ification of $X$.

This dual $G$-ification fails to be weak* standard. Indeed, a
weak* continuous completely contractive coefficient projection
onto $\bC I$ would give a normal state $\varphi$ on $B(\cK)$
with $\varphi(\pi(g))=\tau(g)$ for all $g\in G$. Hence
$\varphi\circ\pi=\tau$, so by weak* density of $A$ in $A^{**}$
we have $\varphi\circ\widetilde\pi=\tau_R\circ r$. This gives
\[
 1=\varphi(\widetilde\pi(q))=\tau_R(r(q))=0.
\]
Thus the finite index hypothesis in the last
remark of Section~\ref{sec:characterization} is essential for
canonicity.

Finally, $\pi$ is faithful on each $A_n$ and hence on $A$.
Thus $\pi(A)$ has a tracial state and $\cK$ is infinite
dimensional. But $B(\cK)$ has no tracial state, since such a
state would take the value $1$ on the range projections of
two isometries with orthogonal ranges. Hence the norm closed
span of $\pi(G)$ is $\pi(A)\subsetneqq B(\cK)$. By
Corollary~\ref{gif:innerrecognition}, $B(\cK)$ with these
actions cannot be an operator space $G$-ification of any
central $H$-modular operator space. Thus local finiteness
of $G$ cannot replace finiteness in
Corollary~\ref{gif:finiteinner}.
\end{example}

\begin{example}[The integer Heisenberg group]\label{heisenberg}
Let
\[
 G=\langle u,v,z\mid z\text{ central},\ uv=zvu\rangle,\qquad H=\langle z\rangle,
\]
and let $X$ be any nonzero complex operator space. Fix $\theta\in\bR$, set
$\omega=e^{2\pi i\theta}$, and let $H$ act on $X$ by
$zx=xz=\omega x$ for every $x\in X$. We shall see that if $\theta$ is
irrational then $X$ has a unique operator
space $G$-ification, even though $(G,H)$ is not admissible. If $\theta$ is
rational then $X$ has a continuum of reasonable
$G$-ifications, which are pairwise nonisometric  as $G$-ifications, and has no smallest reasonable one.

Setting $z=e$ in the presentation leaves two commuting generators with
no further relations. Thus $G/H\cong\bZ^2$, with $uH$ and $vH$ corresponding
to the two standard generators. Also $z$ has infinite order. Indeed, the
matrices $I+E_{12}, I+E_{23}, I+E_{13}$ in $M_3(\bZ)$ satisfy the relations
for $u,v,z$, respectively, and $(I+E_{13})^r=I+rE_{13}$. Consequently each
$g\in G$ has a unique expression $u^mv^nz^r$, with $m,n,r\in\bZ$.
These matrices identify $G$ with $\operatorname{UT}_3(\bZ)$,
the group of upper triangular $3\times 3$ integer matrices
with all diagonal entries equal to $1$, since the three
entries above the diagonal  of $u^mv^nz^r$ are $m,n,mn+r$
in positions $(1,2),(2,3),(1,3)$, respectively. Since $H$ and $G/H$ are abelian, $G$ is amenable.

\smallskip\noindent\textbf{The canonical $G$-ification for all $\theta$.}
Let $A_\theta$ be the universal unital $C^*$-algebra generated by unitaries
$U,V$ satisfying $UV=\omega VU$. Such unitaries exist on
$\ell^2(\bZ)$, for instance $Ue_j=\omega^je_j$ and $Ve_j=e_{j+1}$.
We claim that, completely isometrically,
\[
 X_G\cong A_\theta\otimes_{\min} X,\qquad
 u^mv^n\fE_X(x)\longmapsto U^mV^n\otimes x .
\]
The assignments $u\mapsto U$, $v\mapsto V$, $z\mapsto\omega1$ give a
unitary representation $\pi$ of $G$ in $A_\theta$. Represent $A_\theta$ faithfully
and unitally on $K$ and $X$ completely isometrically on $L$. Then
$Y=A_\theta\otimes_{\min} X\subseteq B(K\otimes_2 L)$ is invariant under left and right
multiplication by $\pi(g)\otimes I_L$. Indeed,
\[
 g(a\otimes x)k=\pi(g)a\pi(k)\otimes x .
\]
The same holds for linear combinations of the representing unitaries
and hence, by norm closure, for the image of $C^*(G)$. Thus $Y$ is a
$C^*(G)$-operator bimodule. On either side of $Y$, $z$ acts by $\omega$.
The complete isometry $j(x)=1\otimes x$ therefore intertwines the
$H$-actions. Also $j(X)$ commutes with $G$, since
\[
 (u^mv^nz^r)j(x)=\omega^r U^mV^n\otimes x=j(x)(u^mv^nz^r).
\]
The translates $U^mV^n\otimes X$ span a dense subspace of $Y$, since the relation
$UV=\omega VU$ reduces every word in $U,V$ and their adjoints to a scalar
multiple of a monomial $U^mV^n$.

\smallskip\noindent\textbf{The coefficient projection.}
Averaging the gauge action $\alpha_{s,t}:(U,V)\mapsto(sU,tV)$ of
$\mathbb T^2$ on $A_\theta$ gives $E(a)=\tau(a)1$, where $\tau$ is the
canonical trace (see \cite[Section 1]{RiefNc}). 
Indeed, $\alpha_{s,t}(U^mV^n)=s^mt^nU^mV^n$. Thus $P=E\otimes I_X$
is a completely contractive projection of $Y$ onto $j(X)$ satisfying
\[
 P(U^mV^n\otimes x)=\delta_{m0}\delta_{n0}\,1\otimes x.
\]
For a finite sum $y=\sum_{m,n}U^mV^n\otimes x_{mn}$ we have
$P((u^av^b)^{-1}y)=1\otimes x_{ab}$, since only the $(a,b)$-term
is translated into the identity coset. Thus $y=0$ forces every
$x_{ab}=0$, proving directness. Hence $(Y,j)$ is standard by
Definition~\ref{def:abs-Gif}. Since $G$ is amenable,
\cite[Theorem~4.4]{BA} identifies it completely isometrically
with $X_G$ as claimed.

We recall that  $\Ad_g(w)=gwg^{-1}$ for
$g\in G$ and $w\in W$. Each $\Ad_g$ is a complete isometry.
We have $\Ad_{gh}=\Ad_g\Ad_h$.

\smallskip\noindent\textbf{The irrational case.}
Suppose $\theta$ is irrational. We show that \emph{every} $G$-ification
$(W,\Phi)$ of $X$ is standard. On $Y=A_\theta\otimes_{\min}X$ we obtained
the coefficient projection by averaging $\alpha_{s,t}\otimes I_X$.
On $W$ we have no such action a priori, but we can always average the
conjugations $\Ad_g$ defined above. Since $\Phi(X)$ commutes with $G$,
we have
\[
 \Ad_g\big(a\Phi(x)\big)=ga\Phi(x)g^{-1}=(gag^{-1})\Phi(x),
 \qquad a,g\in G,\quad x\in X.
\]
Write $w_{mn}(x)=u^mv^n\Phi(x)$. Since $uvu^{-1}=zv$ and
$vuv^{-1}=z^{-1}u$, centrality of $z$ gives
\[
 uv^nu^{-1}=(zv)^n=z^nv^n,\qquad
 vu^mv^{-1}=(z^{-1}u)^m=z^{-m}u^m,\qquad m,n\in\bZ.
\]
It follows that
\[
 \begin{aligned}
 \Ad_u(w_{mn}(x))&=u^m(uv^nu^{-1})\Phi(x)=u^mv^nz^n\Phi(x)
                  =\omega^n w_{mn}(x),\\
 \Ad_v(w_{mn}(x))&=(vu^mv^{-1})v^n\Phi(x)=u^mv^nz^{-m}\Phi(x)
                  =\omega^{-m} w_{mn}(x),
 \end{aligned}
\]
since $z^r\Phi(x)=\Phi(z^rx)=\omega^r\Phi(x)$. On
$Y=A_\theta\otimes_{\min}X$ these conjugations act on $A_\theta$
alone. Indeed, $UVU^*=\omega V$ and $VUV^*=\omega^{-1}U$, so for
$a\in A_\theta$ and $x\in X$,
\[
 \begin{aligned}
 \Ad_u(a\otimes x)&=UaU^*\otimes x=\alpha_{1,\omega}(a)\otimes x,\\
 \Ad_v(a\otimes x)&=VaV^*\otimes x=\alpha_{\omega^{-1},1}(a)\otimes x.
 \end{aligned}
\]

\noindent\textbf{Averaging the conjugations.}
For $N\geq1$ put
\[
 T_N=\frac{1}{N^2}\sum_{j,k=0}^{N-1}\Ad_{u^jv^k},
 \qquad D_N(\lambda)=\frac1N\sum_{j=0}^{N-1}\lambda^j,\qquad \lambda\in\mathbb T.
\]
The map $\Ad_{u^jv^k}=\Ad_u^j\Ad_v^k$ acts on $w_{mn}(x)$ by
$\omega^{jn-km}$. Thus the double sum factors as
\[
 \begin{aligned}
 T_N(w_{mn}(x))
 &=\left(\frac1N\sum_{j=0}^{N-1}\omega^{jn}\right)
   \left(\frac1N\sum_{k=0}^{N-1}\omega^{-km}\right)w_{mn}(x)\\
 &=D_N(\omega^n)D_N(\omega^{-m})\,w_{mn}(x).
 \end{aligned}
\]
Now $D_N(1)=1$, whereas for $\lambda\ne1$ we have
$|D_N(\lambda)|=|1-\lambda^N|/(N|1-\lambda|)\to0$.
Since $\omega$ has infinite order, at least one of $\omega^n,\omega^{-m}$
differs from $1$ whenever $(m,n)\ne(0,0)$. Thus the product tends to
zero on each such translate and equals $1$ on $\Phi(X)$. For every
finite sum $w=\sum_{m,n}w_{mn}(x_{mn})$ we therefore have
\[
 T_N(w)\longrightarrow P_0(w):=\Phi(x_{00})\qquad\text{in norm}.
\]
Each $T_N$ is an average of complete isometries. Thus for any matrix
$[y_{ij}]$ of finite sums, entrywise norm convergence at this fixed
matrix size gives
\[
 \big\|[P_0(y_{ij})]\big\|
   =\lim_{N\to\infty}\big\|[T_N(y_{ij})]\big\|
   \le \big\|[y_{ij}]\big\|.
\]
By density $P_0$ extends to a completely contractive projection of $W$
onto $\Phi(X)$ annihilating all the other translates. Hence $(W,\Phi)$ is
standard. By \cite[Theorem~4.4]{BA} there is a surjective complete isometry
$W\to X_G$ taking $g\Phi(x)$ to $g\fE_X(x)$ for every $g\in G$, $x\in X$.

\smallskip\noindent\textbf{Failure of admissibility.}
This gives the conclusion of Corollary~\ref{innerunique} although $(G,H)$ is not
admissible. Indeed, admissibility applied to $u^2\notin H$ and $z\in H$
would give an automorphism $\gamma$ fixing $H$ pointwise with
$\gamma(u)^2=\gamma(u^2)=u^2z$. But $u^2z$ is not a square. If $g^2=u^2z$,
then $2(gH)=2(uH)$ in $G/H\cong\bZ^2$. Since this group is torsion free,
$gH=uH$, so $g=uz^r$ for some $r\in\bZ$. Then $g^2=u^2z^{2r}$, forcing
$2r=1$, a contradiction.

Because of space limitations, we omit the proof of the assertions
concerning the rational case in the first paragraph of this example.
\end{example}

\noindent\textbf{Remark} (The discrete rational Heisenberg group).  \noindent\textbf{Remark} (The discrete rational Heisenberg group).
We sketch an example of an increasing sequence of groups $G_n$
with union $G$, for which, with a suitable action of the center
on $X$, uniqueness of the reasonable $G_n$-ification fails at
\emph{every} stage, yet $X$ has a unique $G$-ification.

Consider the discrete rational Heisenberg group
$G_{\bQ}=\operatorname{UT}_3(\bQ)$ of \cite[Example~5.5]{BA}.
Write $u(a)=I+aE_{12}$, $v(b)=I+bE_{23}$ and
$z(c)=I+cE_{13}$, so that $H_{\bQ}=Z(G_{\bQ})=z(\bQ)$.
As shown there, for any nontrivial character
$\chi:\bQ\to\mathbb T$, the action $z(c)x=\chi(c)x$
gives rise to a unique $G_{\bQ}$-ification of $X$.
This also follows from Corollary~\ref{innerunique}.


We have $G_{\bQ}=\bigcup_{n\ge1}G_n$ with $G_n\subseteq G_{n+1}$, where
\[
 G_n=\langle u(1/n!),v(1/n!)\rangle,\qquad
 H_n=G_n\cap H_{\bQ}=\langle z(1/(n!)^2)\rangle.
\]
Indeed, scaling the first two coordinates by $1/n!$ and the central one
by $1/(n!)^2$ identifies $(G,H)$ with $(G_n,H_n)$, and $n!$ eventually
clears the denominators of any rational triple. On restriction to $H_n$
the central generator acts by $\omega_n=\chi(1/(n!)^2)=e^{2\pi i\theta_n}$.
Since $\omega_n^{(n!)^2}=\chi(1)$, all $\theta_n$ are irrational if
$\chi(1)$ has infinite order, and all are rational otherwise. Thus
Example~\ref{heisenberg} gives uniqueness at every stage in the first
case, and a continuum of reasonable $G_n$-ifications with no smallest
one at every stage in the second. For instance, $\chi(c)=e^{2\pi ic}$
is nontrivial on $\bQ$ but $\chi(1)=1$. Here uniqueness fails at
\emph{every} stage and holds for the union. Compare this with \cite[Example~5.3]{BA},
where uniqueness
also fails at every stage but holds for the union.
There the groups at each stage are finite
 and already the next stage forces all the canonical matrix norms at the preceding stage.

\section{Closing remarks and Acknowledgements.}

We thank Mehrdad Kalantar for a number of helpful discussions and for raising several questions concerning the `norm $G$-ification' in this  paper.
Indeed most of the material up to and including Proposition 4.10, which stretch contains many of the results of widest interest, was worked out in 2024
and we thank Mehrdad  for several discussions around that time. 
   AI was only used in this stretch of the paper for literature references, background information on topics such as amenability, some typesetting in limited places,  and simplifying 
 a couple of our arguments.  In particular, our original proof of uniqueness of the reasonable $G$-ification of ergodically representable operator spaces (assuming amenability) was replaced in the present version by the route 
 via the `uniqueness of standard $G$-ifications' result from \cite{BA}.  This gave not only a slightly shorter proof of `reasonable uniqueness', but also a conceptually clearer picture of the relation between `reasonable' and `standard'.   In proofs of  many results in the paper after 4.10  
 we used AI somewhat sparingly and carefully, but more extensively.  Much of this was done 
 in order to a)\ meet a deadline for submission, b)\ because several of these results are perhaps more of `academic interest' rather than central at this time, and c)\ to ensure that we were being quite systematic and that we essentially had the best results
  for the readers' convenience, by e.g.\ generating interesting examples. 
 We carefully checked and modified all such contributions, and  take  full responsibility for the  integrity and accuracy of all citations. 

In a forthcoming work we discuss the case that $G$ is compact.  In particular we remark that if $H$ is an open central subgroup of compact $G$ then $G/H$ is finite and most of the techniques in the present paper carry over with few changes.
Indeed in this case every left coset $gH$ is open, and these cosets cover $G$, so finitely many cover $G$ by compactness. Since distinct cosets are disjoint, these are all the cosets. Hence $m=[G:H]<\infty.$  In particular the important 
formula $V_g^* I(F) V_k = \rho(F(g k^{-1}))$ still holds, which is so important for much of our paper.

\end{document}